\documentclass[11pt]{amsart}
\usepackage{amsmath,amssymb,mathtools}
\usepackage[margin=1.15in]{geometry}
\usepackage{tikz,booktabs,graphicx}
\usetikzlibrary{arrows.meta,positioning,patterns}
\usepackage[hidelinks]{hyperref}
\hypersetup{pdftitle={A sharp Serrin-type uniqueness threshold for the Oseen system via pressure-induced concentration},pdfsubject={Uniqueness for parabolic systems with prescribed drift},pdfkeywords={Oseen system, Serrin threshold, nonuniqueness, Leray projection}}
\numberwithin{equation}{section}
\newtheorem{theorem}{Theorem}
\newtheorem{lemma}[theorem]{Lemma}
\newtheorem{proposition}[theorem]{Proposition}
\newtheorem{corollary}[theorem]{Corollary}
\theoremstyle{remark}
\newtheorem{remark}[theorem]{Remark}
\newcommand{\Pp}{\mathbb P}
\newcommand{\Qq}{\mathbb Q}
\newcommand{\R}{\mathbb R}
\newcommand{\T}{\mathbb T}
\newcommand{\norm}[1]{\left\|#1\right\|}
\newcommand{\ip}[2]{\left\langle #1,#2\right\rangle}
\title[Sharp uniqueness threshold for Oseen]{A sharp Serrin-type uniqueness threshold for the Oseen system via pressure-induced concentration}
\subjclass[2020]{Primary 35A02, 35K40; Secondary 35Q30, 47D03}
\keywords{Oseen system, Serrin-type threshold, rough drift, weak initial trace, nonuniqueness, Leray projection, energy concentration}
 \author{Francisco Javier Fern\'andez Fern\'andez}
 \address{Universidade de Santiago de Compostela}
\email{fjavier.fernandez@usc.es}
\date{\today}
\begin{document}
\begin{abstract}
We establish a sharp Serrin-type mixed-norm threshold for uniqueness of distributional energy-class solutions to the evolutionary Oseen system on $\R^3$ and $\T^3$. For a divergence-free drift in $L^p_tL^q_x$ with $2/p+3/q\leq1$, the equation implies strong $L^2$ continuity and global energy equality, without assuming energy admissibility. Conversely, in each domain we construct one divergence-free drift belonging simultaneously to every mixed space with $2/p+3/q>1$, and to none on or below the critical line. It is continuous in time in $L^2$, square integrable in time in $H^1$, zero initially and smooth at positive times. For every positive viscosity the same drift admits a nonzero solution with zero weak initial trace and positive limiting kinetic energy. The construction uses smoothing commutators of spatially separated projected transports to transfer localized solenoidal profiles between scales, followed by a concentration cascade and a limit of homogeneous viscous evolutions launched from the concentrated profiles. On the torus the same drift lies in the scalar parabolic uniqueness class. An adaptation of a scalar Fourier argument gives rigidity at the weak-$L^2_tL^\infty_x$ endpoint under positive-time energy admissibility; the witness satisfies a logarithmically weakened time-integrability condition. The vector counterexample violates the global energy inequality with zero datum; the sharpness assertion concerns distributional energy-space integrability, not Leray--Hopf solutions or the nonlinear Navier--Stokes equations.
\end{abstract}
\maketitle
\section{Introduction}\label{sec:intro}
We study the evolutionary Oseen system with a prescribed, divergence-free drift $b$:
\begin{equation}\label{eq:oseen}
 \partial_t u-\nu\Delta u+(b\cdot\nabla)u+\nabla p=0,
 \qquad \operatorname{div}u=\operatorname{div}b=0,
\end{equation}
where $\nu>0$. The domain is either $\R^3$ or the flat cubic torus $\T^3=(\R/2\pi\mathbb Z)^3$. In this paper Oseen refers to the prescribed-drift system, not just its classical constant-drift version. The question is whether the distributional formulation of \eqref{eq:oseen}, together with the spatial and temporal integrability of an energy solution, determines the solution uniquely from its weak initial trace.
In particular, there is no stretching term $(u\cdot\nabla)b$, and $b$ is prescribed independently of $u$.

For smooth solutions, testing the equation with $u$ gives
\[
 \frac12\frac{d}{dt}\norm{u}_2^2+\nu\norm{\nabla u}_2^2=0.
\]
The transport and pressure terms disappear by incompressibility. At the regularity of interest here, however, the test $u$ requires justification. Indeed, if both $b$ and $u$ belong to $L^\infty_tL^2_x\cap L^2_tH^1_x$, Sobolev embedding (\cite[Section 9.3, Theorem 9.9, p.~278]{Brezis2011}, with localization on the fixed torus) and interpolation yield $b\in L^4_tL^3_x$ and $u\in L^2_tL^6_x$. Consequently the projected time derivative is controlled in $L^{4/3}_tH^{-1}_x$; these estimates do not give $L^2_tH^{-1}_x$. The classical Hilbert-triple chain rule therefore does not apply directly. This failure of an estimate alone does not establish nonuniqueness. We show that the full critical and subcritical Serrin region gives automatic energy equality, and construct a single drift meeting every strictly supercritical mixed-norm condition for which the initial energy balance fails.

\subsection{Main result}
Let $H=L^2_\sigma(\Omega)$ be the real Hilbert space of distributionally divergence-free square-integrable vector fields, and set $H^m_\sigma=H^m(\Omega)^3\cap H$. We use ordinary Lebesgue measure on both domains. We abbreviate $L^p(0,T;L^q(\Omega))$ as $L^p_tL^q_x$ and use analogous notation for other spatial spaces. Norms with a subscript $q$ are spatial $L^q$ norms; $\asymp$ denotes two-sided bounds by positive constants. Weak continuity in $H$ is denoted by $C_w([0,T];H)$. On a torus the constant modes are included in $H$.

For clarity, we say that $u$ is a distributional solution with initial datum $u_0\in H$ if $u\in L^\infty(0,T;H)\cap L^2(0,T;H^1_\sigma)$ and
\begin{equation}\label{eq:weak}
 \begin{split}
 &-\int_0^T (u,\partial_t\phi)\,dt
 +\nu\int_0^T (\nabla u,\nabla\phi)\,dt
 -\int_0^T\!\int_\Omega (u\otimes b):\nabla\phi\,dx\,dt\\
 &\hspace{35mm}=(u_0,\phi(0))
 \end{split}
\end{equation}
for every smooth solenoidal test field $\phi$ compactly supported in $[0,T)\times\R^3$, or smooth periodic in space and supported away from $T$ in time. Here $(u\otimes b)_{ij}=u_i b_j$ and $(\nabla\phi)_{ij}=\partial_j\phi_i$. All terms are well-defined for the constructed drift and for the drifts in Theorem~\ref{thm:sharp}(1). The definition does not include an energy inequality. We will also recover a pressure so that the equation holds for unrestricted vector tests.

\begin{theorem}\label{thm:main}
For each choice $\Omega=\R^3$ or $\T^3$, there exist $T>0$ and a real, divergence-free field
\[
 b\in C([0,T];H)\cap L^2(0,T;H^1_\sigma),\qquad b(0)=0,
\]
smooth for positive times, such that for every $\nu>0$ there is a distributional solution $u_\nu\in C_w([0,T];H)\cap L^2(0,T;H^1_\sigma)$ of \eqref{eq:oseen} in the sense of \eqref{eq:weak}, with $u_\nu(0)=0$ weakly in $H$ and $\lim_{t\downarrow0}\norm{u_\nu(t)}_2=1$. The full equation has a pressure $p_\nu\in L^{5/3}((0,T)\times\Omega)$. The same $b$ works for all $\nu$. Moreover $u_\nu$ is strongly continuous for positive times and
\[
 \tfrac12\norm{u_\nu(t)}_2^2+\nu\int_0^t\norm{\nabla u_\nu(s)}_2^2\,ds=\tfrac12,
 \qquad 0<t\le T.
\]
\end{theorem}

The nonzero solution and the zero solution have the same drift and initial datum. Notice that the limiting norm is one even though the initial vector is zero. In particular the solution violates the energy inequality with zero datum. The theorem concerns distributional solutions in the functional energy class; it makes no assertion of nonuniqueness of Leray--Hopf solutions or of solutions continuous in $H$ on the entire interval.

\subsection{Sharpness in the mixed-norm scale}
The construction has a precise consequence for the classical Serrin exponents. The sufficient direction below is a direct energy argument; the difficult direction is the construction, including the simultaneous two-sided mixed-norm bounds. Both directions use \eqref{eq:weak}, which prescribes the datum through the initial term and does not impose an energy inequality or strong continuity.
\begin{theorem}[Sharp Serrin-type threshold]\label{thm:sharp}
Let $\Omega=\R^3$ or $\T^3$, $T>0$, $\nu>0$, and $1\leq p,q\leq\infty$, with $1/\infty=0$.
\begin{enumerate}
\item If $2/p+3/q\leq1$ and the real drift $b\in L^p_tL^q_x$ is distributionally divergence-free, every distributional solution in the sense of \eqref{eq:weak} admits a representative in $C([0,T];H)$ with $u(0)=u_0$ and satisfies
\begin{equation}\label{eq:serrinenergy}
 \tfrac12\norm{u(t)}_2^2+\nu\int_s^t\norm{\nabla u(r)}_2^2\,dr
 =\tfrac12\norm{u(s)}_2^2,\qquad 0\leq s\leq t\leq T.
\end{equation}
In particular there is at most one velocity in the distributional energy class for each prescribed datum. Two solutions for the same drift satisfy $\norm{u_1(t)-u_2(t)}_2\leq\norm{u_1(0)-u_2(0)}_2$.
\item For each domain and each prescribed $T>0$, there is a drift with the regularity of Theorem~\ref{thm:main}, independent of $\nu$, such that simultaneously for all $1\leq p,q\leq\infty$,
\begin{equation}\label{eq:sharpregion}
 b\in L^p_tL^q_x\quad\Longleftrightarrow\quad 2/p+3/q>1.
\end{equation}
The same drift gives nonuniqueness in the distributional energy class for zero initial datum for every $\nu>0$.
\end{enumerate}
Consequently the threshold $2/p+3/q\leq1$ is sharp as a universal mixed-norm uniqueness criterion in this solution class, even among drifts that also belong to $C_tL^2_\sigma\cap L^2_tH^1_\sigma$.
\end{theorem}
\begin{proof}
For part (1), put $X=H^1_\sigma(\Omega)$. The condition implies $3\leq q\leq\infty$. Write $\theta=3/q$, $r=2q/(q-2)$ for finite $q$, and $r=2$ if $q=\infty$. Sobolev embedding and interpolation give
\[
 \norm{u(t)}_r\leq C\norm{u(t)}_2^{1-\theta}\norm{u(t)}_{H^1}^{\theta}.
\]
For $\R^3$ use \cite[Theorem 9.9, p.~278]{Brezis2011} with spatial dimension three and Sobolev exponent two; on the fixed torus apply that inequality to a periodic extension multiplied by a smooth cutoff equal to one on a fundamental cell. The estimate at $\theta=0$ is simply the $L^2$ norm. With $a=2/\theta$ ($a=\infty$ when $\theta=0$), this yields $u\in L^a_tL^r_x$. Since $1/q+1/r=1/2$ and $1/p+1/a\leq1/2$, H\"older's inequality gives
\begin{equation}\label{eq:serrinproduct}
 \norm{|b||u|}_{L^2_tL^2_x}
 \leq C T^{1/2-1/p-\theta/2}\norm{b}_{L^p_tL^q_x}
 \norm{u}_{L^\infty_tL^2_x}^{1-\theta}
 \norm{u}_{L^2_tH^1_x}^{\theta}.
\end{equation}
At $\theta=0,1$ the factor with zero exponent is omitted. In particular at the endpoints $(p,q)=(2,\infty),(\infty,3)$ the estimate uses, respectively, $u\in L^\infty_tL^2_x$ and $u\in L^2_tL^6_x$. No temporal continuity of the drift is needed.
The space-time divergence condition implies $\operatorname{div}b(t)=0$ for almost every $t$, by testing with separable time and space tests and taking a countable dense family of spatial tests on compact sets. The product in \eqref{eq:serrinproduct} is measurable with values in the separable space $L^2_x$, also for $q=\infty$.

For $\psi\in X$ define $g(t)\in X^*$ by
\[
 \langle g(t),\psi\rangle=-\nu(\nabla u(t),\nabla\psi)
 +\int_\Omega (u(t)\otimes b(t)):\nabla\psi\,dx.
\]
By \eqref{eq:serrinproduct}, $g\in L^2(0,T;X^*)$. Interior tests in \eqref{eq:weak} give $u'=g$ in $\mathcal D'(0,T;X^*)$, using density of the solenoidal spatial tests in $X$. On the torus this follows by Fourier truncation, including the constant modes. On $\R^3$, first truncate the Fourier transform of a field in $X$ to annuli separated from zero and infinity. Each resulting solenoidal field $z$ is the curl of an $H^2$ vector potential with Fourier transform $i\xi\times\widehat z/|\xi|^2$. Approximate this potential in $H^2$ by compactly supported smooth potentials and take their curls; then let the annuli exhaust the frequencies. This proves the required density. The variational formulation thus eliminates the pressure without applying a projection to an arbitrary distribution.

The Hilbert-triple identity in Appendix~\ref{app:chain} now supplies strong continuity and the chain rule. Comparing its integration by parts against temporal tests times smooth solenoidal spatial tests in \eqref{eq:weak} identifies the strong trace at zero with $u_0$ by density in $H$. Any weakly continuous representative agrees with this representative at every time.

For almost every $t$, approximate $u(t)$ in $H^1$ by compactly supported smooth fields (or smooth periodic fields). For smooth approximants $z$, $\int b_j z_i\partial_j z_i=0$ by distributional incompressibility, applied to $|z|^2/2$. Solenoidality of the approximants is not required for this cancellation. Passage to the limit follows from $H^1\hookrightarrow L^r$ and the bound $\norm{b(t)}_q\norm{z}_r\norm{\nabla z}_2$, valid also for $q=3,\infty$. In time the transport pairing is integrable by \eqref{eq:serrinproduct} and $\nabla u\in L^2_tL^2_x$. Testing $u'=g$ by $u$ in the chain rule therefore gives \eqref{eq:serrinenergy} for every pair of times. Linearity and the same identity for the difference give contractivity and uniqueness.

Part (2) follows from the construction of Theorem~\ref{thm:main} and the two-sided pulse estimates leading to \eqref{eq:membership} in Section~\ref{sec:consequences}. These estimates hold for one fixed choice of the stage parameters, not choices depending on $p,q$ or $\nu$. To obtain any prescribed $T>0$, choose the starting index in the cascade so that its terminal time $T_*<T$. Extend the drift by zero (it already vanishes near $T_*$), and continue $u_\nu$ after $T_*$ by the heat evolution with datum $u_\nu(T_*)$. Strong continuity at $T_*$ gives the distributional identity across the join; the energy identity of the heat evolution preserves the energy-class bound. The mixed-norm membership is unchanged. The nonzero solution and the zero solution have the same drift and datum in exactly the class used in part (1). Thus no exponent pair in the strictly supercritical region can yield a universal uniqueness statement in that class.
\end{proof}

The universal quantifier in part (1) is essential: part (2) does not say that every strictly supercritical drift causes nonuniqueness. It says that no such mixed-norm condition, even combined with the energy regularity of the drift, can guarantee uniqueness for all drifts. Proposition~\ref{prop:lorentz} treats the weak-$L^2_t L^\infty_x$ endpoint under a positive-time energy inequality, rather than a general Lorentz-space uniqueness criterion. Section~\ref{sec:consequences} also records a logarithmic integrability property of the constructed drift.

\begin{proposition}[Weak-$L^2$ time endpoint with positive-time energy inequality]\label{prop:lorentz}
Let $\Omega=\R^3$ or $\T^3$, $\nu>0$, and let $b$ be solenoidal with $b\in L^{2,\infty}_tL^\infty_x$. Suppose $w\in L^\infty_t H\cap L^2_{\mathrm{loc}}((0,T);H^1_\sigma)$ solves \eqref{eq:oseen} distributionally with zero weak initial datum, and
\[
 \norm{w(t)}_2^2+2\nu\int_s^t\norm{\nabla w(r)}_2^2\,dr\le\norm{w(s)}_2^2
\]
for almost every $s\in(0,T)$ and almost every $t\in(s,T)$. Then $w=0$. In particular, if in addition $b$ is bounded on every closed positive-time strip, two distributional energy-class solutions with the same weak initial datum coincide.
\end{proposition}
\begin{proof}
We adapt Cheskidov and Liu's scalar argument \cite[Theorem 3(ii) and Proposition 11]{CL2026}. Put $M=\operatorname{ess\,sup}_t\norm{w(t)}_2$ and $K=\sup_{\lambda>0}\lambda|\{t:\norm{b(t)}_\infty>\lambda\}|^{1/2}$. The energy inequality, first with permissible starting times decreasing to zero and then with end times tending to $T$, gives $\int_0^T\norm{\nabla w}_2^2\le M^2/(2\nu)$. By layer cake, $\int_0^t\norm b_\infty\le2K\sqrt t$; hence $w\otimes b\in L^1_tL^2_x$.

Let $\Pi_N$ be the orthogonal Fourier cutoff to $|\xi|\le N$. It commutes with the Leray projection and the heat semigroup; $\norm{\Pi_N\Pp\operatorname{div}F}_2\le N\norm F_2$ by Plancherel. The band-limited equation is an $H$-valued equation with bounded Laplacian and $L^1_tH$ forcing. To justify it from distributional tests, use density of smooth solenoidal tests in $H^2_\sigma$ (on $\R^3$, use the annular Fourier truncation and curl-potential argument used for Theorem~\ref{thm:sharp}, with one extra derivative). The truncated evolution is absolutely continuous, extends strongly to zero, and its initial value is zero by the weak trace. Thus
\[
 \Pi_Nw(t)=-\int_0^t e^{\nu(t-r)\Delta}\Pi_N\Pp\operatorname{div}(w\otimes b)(r)\,dr,
 \qquad \norm{\Pi_Nw(t)}_2\le2NKM\sqrt t.
\]
The estimates hold for all rational $N>0$ on a common full-measure set of times and then for real $N$ by continuity from above of the Fourier cutoffs. The torus zero mode is included. If $K=0$ or $M=0$, the conclusion follows at once.

Otherwise, if $w\ne0$, choose a time $s_*>0$ with $m=\norm{w(s_*)}_2>0$ such that $\norm{w(t)}_2\ge m$ for almost every $t<s_*$ (by Fubini and the inequality). Taking $N=m/(4KM\sqrt t)$, the low-frequency norm is at most $m/2$ and the high-frequency norm is at least $m/2$. Consequently $\norm{\nabla w(t)}_2^2\ge m^4/(64K^2M^2t)$ for almost every $t<s_*$, contradicting finite dissipation. For the last assertion the difference satisfies the energy identity on closed positive intervals by the Hilbert-triple chain rule with bounded drift, so the proposition applies to it.
\end{proof}
Without the positive-time energy inequality, the same cutoff estimate and finite global gradient energy exclude a strictly positive essential lower limit of $\norm{w(t)}_2$ at zero, but do not by themselves prove uniqueness. The difference of two energy-inequality solutions is not assumed to inherit their inequalities. No boundedness of the Leray projection on $L^\infty$ is used.

\subsection{Relation to previous work}
The corresponding scalar equation has a different uniqueness theory. Bonicatto, Ciampa and Crippa \cite[Definitions 2.1, 2.3 and Theorem 2.7]{BCC2024} prove uniqueness of scalar parabolic solutions on the torus for a divergence-free drift in $L^2_tL^2_x$. Their definition imposes the same energy-space integrability, without assuming the energy inequality in advance. Theorem~\ref{thm:main} shows that this result cannot be extended to the projected vector system just by replacing the scalar with a divergence-free vector field. A precise formulation is given in Section~\ref{sec:consequences}.

There is already a pressure-free route to periodic vector nonuniqueness. Given a two-dimensional periodic scalar solution $\rho$ with divergence-free drift $a$, set
\[
 b=(a_1,a_2,0),\qquad u=(0,0,\rho),
\]
independently of $x_3$. Both fields are solenoidal and the three-dimensional equation holds with zero pressure, by averaging the third component of an arbitrary vector test in $x_3$. Constant rescalings accommodate the period of the torus. This applies to differences of the two solutions with common data in \cite[Theorems 1.1 and 1.2]{MS2025}, and to the bounded-energy zero-datum example of \cite[Theorem 4, Section 8]{CL2026}. Such lifts preserve the energy-space integrability of the scalar, but cannot yield a nonzero solution of this type with $b\in L^2_tL^2_x$, by \cite[Theorem 2.7]{BCC2024}. The direct lift of a nonzero profile independent of the third coordinate also has infinite spatial energy on $\R^3$. Our construction instead retains the energy regularity of the drift itself and uses nonlocal pressure coupling.

Guenther and Roetman \cite[Sections 5--6]{GR2013} treat the constant-drift Oseen system and exhibit a Tychonoff-type zero-datum solution $v(x,y,z,t)=(\varphi(y,t),0,0)$ with spatially constant pressure. This nontrivial shear has infinite spatial $L^2$ norm. Here both the prescribed nonconstant drift and the velocity have finite spatial energy.

Ibdah \cite[Theorems 1.1, 1.3, 2.1 and 3.3]{Ibdah2026} constructs a fundamental matrix under strictly subcritical Serrin assumptions and derives a priori spatial H\"older estimates controlled by additional supercritical drift norms. The latter estimates retain the assumptions of the fundamental-matrix construction. Our drift satisfies the additional $L^\infty_tL^2_x\cap L^2_tL^{q_1}_x$ integrability for finite $q_1>6$, but lies outside the critical and subcritical Serrin classes. A priori smoothing for a constructed evolution does not imply representation of every distributional energy solution by that evolution.

The passive solenoidal vector equation, including the pressure term, is also studied in the inviscid mixing work of Kumar and Weber \cite[Section 2 and Lemma 2.5]{KW2026}; their uniqueness estimate assumes additional spatial regularity of the drift. Kumar \cite[Theorems 1.4 and 1.5]{Kumar2024} considers viscous dissipation in a channel with prescribed boundary data. The Cauchy problem with weak zero initial trace considered here is distinct from that boundary-driven problem. A useful methodological precedent is the scalar inverse-mixing construction of Cheskidov and Liu \cite[Theorem 4 and Section 8]{CL2026}, where diffusion is treated perturbatively. We use this general type of cascade and comparison argument; our contribution is the realization of a spatial dilation by projected transport with quantitative bounds allowing the drift itself to remain in the energy class. For related periodic duality results in larger solution classes, see \cite[Appendix A]{CLuo2022} and \cite[Section 5.3]{Li2026}. The positive direction of Theorem~\ref{thm:sharp} instead assumes the energy-space integrability of the solution and does not require the drift to solve Navier--Stokes. Further comparisons are given after the construction.

Silvestre and Vicol \cite[Theorems 1.1 and 4.1]{SV2012} treat the same Euclidean projected equation (opposite pressure sign, unit viscosity). Their H\"older existence result uses the critical Morrey--Campanato condition $b\in L^p_t M^\beta_x$, $p=2/(1+\beta)$, $-1<\beta\le1$, with an additional small-scale condition at $\beta=-1$. Our zero-datum example is compatible with H\"older existence. On a fixed fraction of pulse times, testing their seminorm \cite[(1.6)--(1.7)]{SV2012} on a ball scaled with a nonconstant pulse gives $[b(t)]_{M^\beta}\gtrsim_\beta\ell_n^{-1-\beta}n^{14}$: use absolute average for $\beta<0$, mean oscillation for $\beta=0$, and oscillation relative to the center for $\beta>0$. The critical finite-$p$ stage costs are at least $cn^{14p-2}$; at $\beta=-1$ the supremum is infinite. These exclusions survive viscosity normalization and do not establish a general Morrey--Campanato uniqueness threshold.

\subsection{Overview of the construction}
The central observation is that two spatially separated transport fields may interact even when their pointwise advective interaction vanishes. For a smooth solenoidal field $a$, let $K_a=\Pp(a\cdot\nabla)$ on solenoidal fields, where $\Pp$ is the Helmholtz projection. If $B$ and $C$ have separated supports, their scalar transport operators commute (their compositions vanish). Their projected operators need not commute: the first transport generates a pressure correction outside its support, which is then acted on by the other transport. Separation makes this interaction smooth. For fixed profiles at distance $d$, the commutator $D=[K_B,K_C]$ has norm $O(d^{-5})$ from $L^2$ to every fixed $H^m$.

\begin{figure}[htbp]
 \centering
\begin{tikzpicture}[font=\normalfont\normalsize,>=Stealth, line cap=round]
  \definecolor{oseenblue}{RGB}{37,78,132}
  \draw[densely dashed,gray] (-.9,0)--(10.9,0);
  \draw[oseenblue,thick,fill=oseenblue!7] (1,0) circle (.58);
  \draw[oseenblue,thick,fill=oseenblue!7] (8.5,0) circle (1.16);
  \foreach \r in {.19,.38}{\draw[oseenblue,->] (1,\r) arc[start angle=90,end angle=-215,radius=\r];}
  \foreach \r in {.38,.76}{\draw[oseenblue,->] (8.5,\r) arc[start angle=90,end angle=-215,radius=\r];}
  \node[above=3pt] at (1,.62) {$B=S_{1/2}V$};
  \node[above=3pt] at (8.5,1.2) {$C=V(\cdot-de_1)$};
  \draw[<->] (1,-1.55)--node[fill=white,inner sep=3pt] {$d$} (8.5,-1.55);
  \draw[gray,densely dotted] (1,-.62)--(1,-1.65) (8.5,-1.2)--(8.5,-1.65);
  \draw[oseenblue,dashed,->] (1.62,.35) to[bend left=22] node[above] {Pressure coupling} (7.4,.42);
  \draw[oseenblue,dashed,->] (7.36,-.38) to[bend left=11] (1.62,-.3);
  \node[align=center,fill=white,inner sep=2pt] at (4.75,-1.02) {$\|B\|_2=\|C\|_2=1$};
  \node[align=center] at (4.75,-2.16) {Disjoint supports; nonlocal interaction};
\end{tikzpicture}
 \caption{Support envelopes of the two axial vortices, not particle paths. The dashed arrows indicate the nonlocal pressure coupling. $B=S_{1/2}V$ and $C=V(\cdot-de_1)$ have disjoint supports and unit $L^2$ norms. The pressure commutator nearly transfers $B$ to $C$; a small correction and a translation then recover $V$ at the origin. No exact support property is asserted for intermediate evolved states.}
 \label{fig:transfer}
\end{figure}
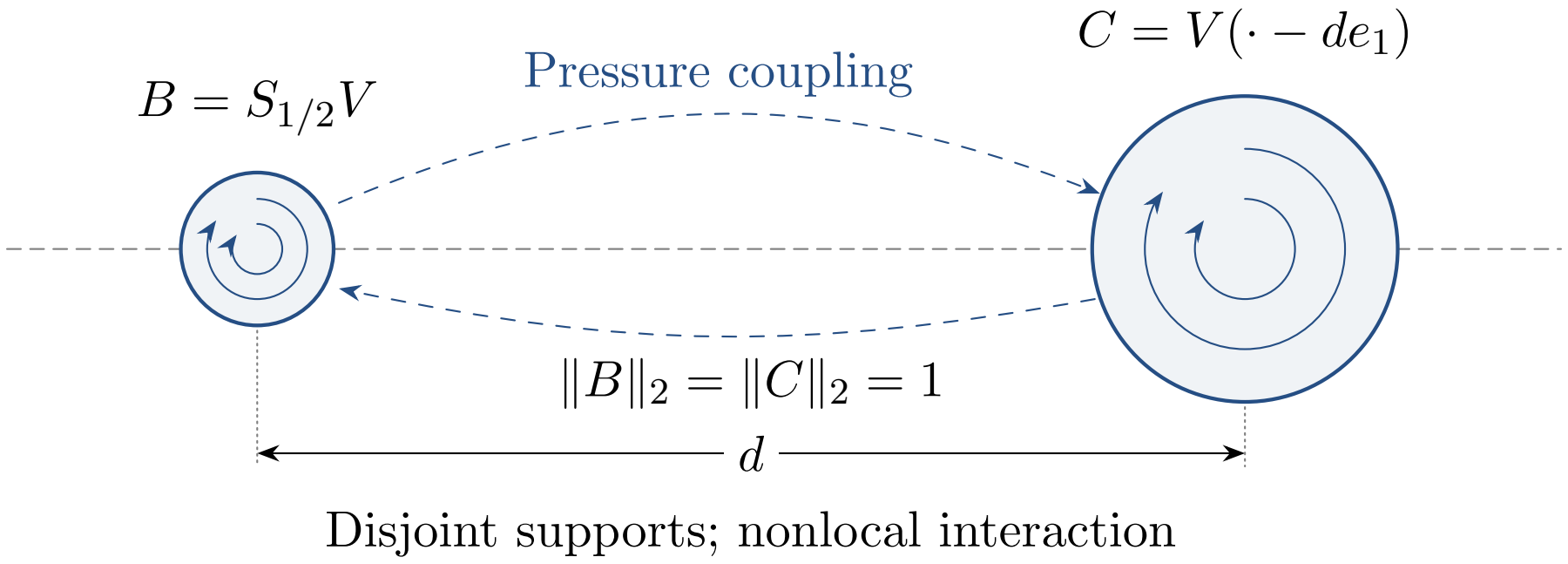

We choose $B$ and $C$ to be axially symmetric vortices of different sizes, each with unit $L^2$ norm. For a profile $V$, write $S_\ell V(x)=\ell^{-3/2}V(x/\ell)$ for its norm-preserving dilation. The leading part of the pressure Hessian of each profile acts as a scalar on the other. More precisely, for $q_d=3/(2\pi d^5)$ we obtain
\[
 DB=-q_d C+O_{L^2}(d^{-6}),\qquad
 DC=q_d B+O_{L^2}(d^{-6}).
\]
Thus the flow generated by $-D$ nearly transfers all of $B$ to $C$ over a time of order $d^5$. The error is controlled in the full Hilbert space, not just in the span of the two profiles. Figure~\ref{fig:transfer} illustrates the geometry.

The effective flow of $D$ is not itself a transport of the required form. We implement it by repeated four-factor group commutators. The key estimate is that each completed loop differs from the identity by a smoothing operator of norm $O(h^2d^{-5})$ from $L^2$ to $H^m$, where $h$ is the pulse length. Since the number of loops is of order $d^5/h^2$, this bound prevents loss of Sobolev control over the entire transfer.

After a small forcing correction and a translation, a single stage connects a profile of scale $1/2$ to one of scale $1$, with the same unit $L^2$ norm at both endpoints. Rescaling and concatenating these stages gives an approximate inviscid solution whose endpoint profiles concentrate at the origin as time tends to zero. A separate pairing estimate identifies its weak trace at all intervening times. The gradient cost and the forcing error are summable. We then launch homogeneous viscous evolutions from the exact node profiles. A comparison estimate and positive-time contractivity give a limit solving \eqref{eq:oseen} with the desired weak trace and positive limiting norm.

Section~\ref{sec:target} states the elementary stage needed for the cascade. The transport groups are constructed in Section~\ref{sec:groups}. Sections~\ref{sec:comm}--\ref{sec:stage} establish the transfer and its cost. Section~\ref{sec:torus} records the modifications on large tori before Section~\ref{sec:cascade} assembles the cascade. Section~\ref{sec:viscous} completes the proof by a limit of viscous evolutions. Two appendices recall the energy identity and justify the periodic pressure estimate.

\section{The elementary stage: what must be constructed}\label{sec:target}
Choose a nonzero real radial $\varphi\in C_c^\infty(\R^3)$ (radial as a smooth function on $\R^3$), and set
\[
 V(x)=c_0\varphi(x)(0,-x_3,x_2),\qquad \norm{V}_2=1.
\]
The derivative of the radial factor is orthogonal to $(0,-x_3,x_2)$, so $\operatorname{div} V=0$. Rotational symmetry and parity give $M=\int V\otimes V=\tfrac12\operatorname{diag}(0,1,1)$. Write $S_\ell V(x)=\ell^{-3/2}V(x/\ell)$ and choose $B=S_{1/2}V$, $C=V(\cdot-de_1)$. The tensor $M$ and the $L^2$ normalization are unchanged by translation and dilation. For large $d$ the supports are disjoint. On a large torus we embed these two compact profiles without overlap and use the same local definitions.

The use of an axial vortex is dictated by the pressure Hessian calculation below. In particular its first component vanishes, and it has equal quadratic mass in the two transverse directions. These properties survive the unitary change of scale. We will show that they give exactly the polarization needed for the transfer.

The construction reduces to the following finite-time statement. Its endpoint identities are exact, although its equation is allowed a small forcing. This is the property that will make it possible to join stages at different scales. The uniform $H^1$ bound will control the viscous cost, and the polynomial drift bound can be absorbed by exponentially decreasing spatial scales.

\begin{proposition}[Elementary stage]\label{prop:stage}
For every $0<\epsilon\le\epsilon_0$, there exist smooth solenoidal fields $U_\epsilon,a_\epsilon,F_\epsilon$ on $[0,1]\times\R^3$ such that
\[
 U_\epsilon(0)=S_{1/2}V,\quad U_\epsilon(1)=V,\quad
 \partial_s U_\epsilon+\Pp(a_\epsilon\cdot\nabla U_\epsilon)=F_\epsilon.
\]
For every fixed integer $m\ge0$,
\[
 \sup_s\norm{U_\epsilon(s)}_{H^m}\le C_m,\qquad
 \sup_s\norm{a_\epsilon(s)}_{H^m}\le C_m\epsilon^{-6},
\]
while $\int_0^1\norm{F_\epsilon}_2\le\epsilon$ and $1-\epsilon\le\norm{U_\epsilon(s)}_2\le1$. The drift and force vanish near both endpoints. The constants are independent of $\epsilon$.
\end{proposition}

The proof is given in Section~\ref{sec:stage}, after the pressure transfer has been constructed. The large-period version is explained in Section~\ref{sec:torus}.

\section{Projected transport groups}\label{sec:groups}
We write $\Pp$ for the orthogonal projection onto $H$ and $\Qq=I-\Pp$. At nonzero frequency $\xi$ the matrix symbol of $\Pp$ is $I-\xi\otimes\xi/|\xi|^2$; at zero frequency on a torus it is the identity. In particular $\Pp$ commutes with spatial derivatives and is contractive in the Fourier Sobolev norms. These facts also apply on a torus of arbitrary period using physical frequencies. Constants in estimates are denoted by $C$ or $C_m$ (not to be confused with the profile $C$ introduced below). They may depend on fixed profiles and the Sobolev order, but are uniform under translations and over sufficiently large tori. Repeated spatial indices are summed.
Here and below $m$ denotes a nonnegative integer. The smooth class $\mathcal S=\bigcap_{m\ge0}H^m_\sigma$ is not assumed to have Schwartz decay.

The first lemma provides the actual unitary groups used in the control construction. Formal skew symmetry by itself would not suffice to define their exponentials on $H$.
\begin{lemma}\label{lem:groups}
Let $a$ be a real smooth solenoidal field, bounded together with all its derivatives. On $H$ there is a strongly continuous unitary group $E_a(t)$ which, on $\mathcal S=\bigcap_{m\ge0}H^m_\sigma$, solves $z'=K_a z$, where $K_a=\Pp(a\cdot\nabla)$. It preserves every $H^m_\sigma$, and
\[
 \norm{E_a(t)}_{H^m\to H^m}\le e^{C_m|t|}
\]
in the derivative Sobolev norm. The constants depend only on finitely many uniform bounds on derivatives of $a$. The class $\mathcal S$ is dense and invariant and the equation is differentiable there in every fixed Sobolev norm.
\end{lemma}
\begin{proof}
Let $J_M$ be the orthogonal cutoff to physical frequencies of modulus at most $M$. The bounded operator $J_MK_aJ_M$ on $H$ has norm at most $M\norm{a}_\infty$ and is skew-symmetric by integration by parts. Its bounded exponential defines a unitary group: differentiation of the squared norm gives conservation, and reversing time gives surjectivity. On $\R^3$ the cutoff range need not be finite-dimensional.

For $z_0\in\mathcal S$, solve $z_M'=J_MK_aJ_Mz_M$, $z_M(0)=J_Mz_0$. Then $J_Mz_M=z_M$. For each multi-index $\beta$ with $|\beta|\le m$, the highest-order transport term cancels in the energy estimate for $\partial^\beta z_M$, since both $J_M$ and $\Pp$ commute with derivatives. The remaining Leibniz terms are sums of $(\partial^\gamma a)\cdot\nabla\partial^{\beta-\gamma}z_M$ with $0<|\gamma|\le|\beta|$, bounded in $L^2$ by $C_m\norm{z_M}_{H^m}$. Summing gives $\norm{z_M(t)}_{H^m}\le e^{C_m|t|}\norm{z_0}_{H^m}$, in either time direction.

In the untruncated equation $z_M'=K_a z_M+r_M$, the residual $r_M=-(I-J_M)K_a z_M$ satisfies $\norm{r_M}_2\le CM^{-1}\norm{z_M}_{H^2}$ by the Fourier cutoff estimate. Subtract the equations for two cutoffs and use skew symmetry on the difference. On $[-S,S]$,
\[
 \sup_{|t|\le S}\norm{z_M(t)-z_N(t)}_2
 \le \norm{(J_M-J_N)z_0}_2+
 \int_{-S}^S(\norm{r_M(r)}_2+\norm{r_N(r)}_2)\,dr.
\]
The right side tends to zero as $M,N\to\infty$. Interpolation with the uniform higher-order bounds gives convergence in $C([-S,S];H^m_\sigma)$ for every fixed $m$. Passing to the integral equation yields $z'=K_a z$ in every fixed Sobolev norm (use convergence one order higher). The energy estimate gives uniqueness for these regular solutions. By time translation and uniqueness they form a group on $\mathcal S$, preserving the $L^2$ norm. Density extends it to a strongly continuous unitary group on $H$; the higher Sobolev estimates and strong continuity in each $H^m$ extend by density in $H^m$. All bounds use physical frequencies and derivative norms, so the constants are independent of the period whenever the coefficient bounds are uniform.
\end{proof}
We write $e^{tK_a}=E_a(t)$. In the following calculations the differentiations are performed on $\mathcal S$, which is invariant under all the groups, and the resulting bounded identities extend by density. No description of the maximal generator domain is needed. A positive-time solution of $z_t+K_a z=0$ is $e^{-tK_a}z_0$; all these operators preserve real fields.

\section{Pressure commutators of separated transports}\label{sec:comm}
We first work on $\R^3$. The purpose of the profile choice below is to make the nonlocal interaction transfer an entire velocity field rather than merely one of its components.

\subsection{The nonlocal commutator}
For smooth solenoidal $u$ let $p_a[u]=\sum_{i,j}R_iR_j(a_ju_i)$, with $R_i=\partial_i(-\Delta)^{-1/2}$ and zero constant Fourier mode on tori, so $-\Delta p_a[u]=\partial_i\partial_j(a_j u_i)$; then $K_a u=a\cdot\nabla u+\nabla p_a[u]$. The pressure has the conventional sign shown here. Set $A=K_B$, $K=K_C$, $D=[A,K]$. On the invariant smooth class, the direct advective compositions vanish: both $B_j C_k$ and $B_j\partial_j C_k$ vanish identically, and likewise with the roles exchanged. Expanding $AKu-KAu$ and retaining the pressure gradients gives
\begin{equation}\label{eq:D}
 D u=\Pp\{(\nabla^2 p_C[u]) B-(\nabla^2p_B[u])C\}.
\end{equation}
\begin{lemma}[Smoothing across separated supports]\label{lem:smoothing}
For $B,C$ as above, the commutator on the invariant smooth class extends to a bounded skew-adjoint operator $D$ on $H$. For every integer $m\ge0$ it satisfies $\norm{D}_{L^2\to H^m}\le C_m d^{-5}$. The compositions $AD,KD$ and the extensions of $DA,DK$ are bounded on $H$ by $C d^{-5}$.
\end{lemma}
\begin{proof}
On $\R^3$, with $N(x)=1/(4\pi|x|)$, for $x$ on the support of $C$,
\[
 \partial_k\partial_l p_B[u](x)=\int\partial_k\partial_l\partial_i\partial_j N(x-y) B_j(y)u_i(y)\,dy.
\]
There is no singular integration in this expression. Derivatives of order $4+r$ of $N$ are bounded by $C_r d^{-5-r}$ on the separated supports. Since $\norm{Bu}_1\le\norm{B}_2\norm{u}_2$, Leibniz's rule, the fixed Sobolev norms of the translated profiles and boundedness of $\Pp$ give, for every integer $m\ge0$,
\begin{equation}\label{eq:smooth}
 \norm{D}_{L^2_\sigma\to H^m_\sigma}\le C_m d^{-5}.
\end{equation}
Antisymmetry on the smooth class follows from that of $A,K$, so the bounded extension of $D$ is skew-adjoint on $H$. Also $AD,KD$ are bounded on $H$ with norms $O(d^{-5})$ by the $H^1$ bound; $DA,DK$ on the smooth class have bounded extensions by adjunction, e.g. $(AD)^*=DA$ there. No claim is made that $A$ or $K$ itself is bounded.
\end{proof}

This estimate uses spatial separation rather than cancellation at a singular integral. Even though the final Helmholtz projection can create tails, its Sobolev operator bound controls the entire result.

\section{Multipolar transfer of localized profiles}\label{sec:rotation}
We now apply the smoothing operator to the two particular vectors $B$ and $C$. Its small norm is not enough on its own: the leading interaction must point in the direction of the target profile. The following computation establishes this property.

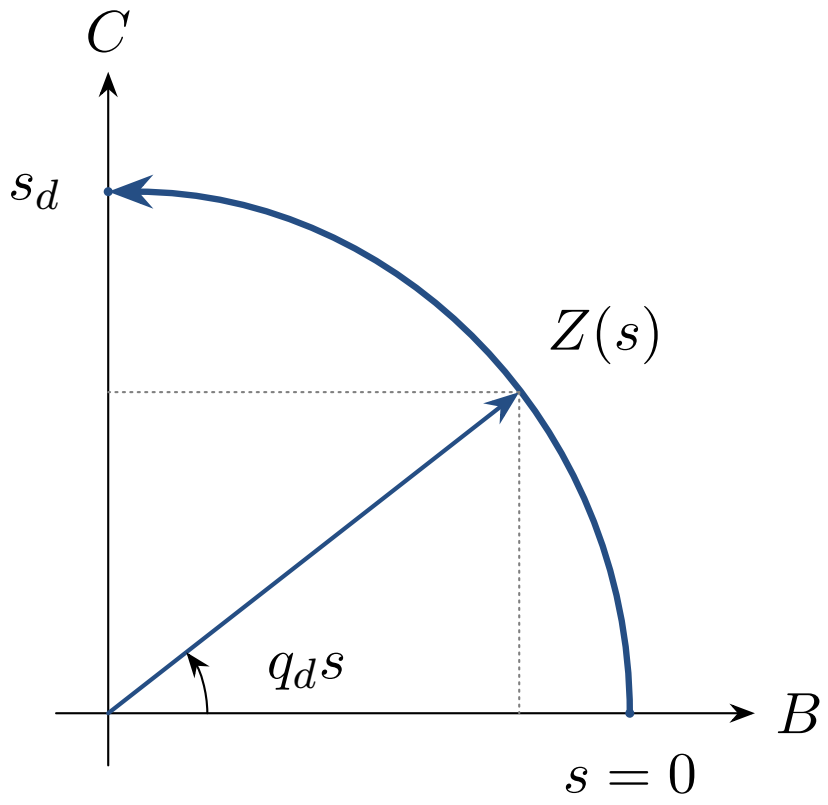
\begin{figure}[htbp]
 \centering
\begin{tikzpicture}[font=\normalfont\normalsize,>=Stealth,line cap=round]
  \definecolor{oseenblue}{RGB}{37,78,132}
  \begin{scope}[x=3.45cm,y=3.45cm]
    \draw[->] (-.1,0)--(1.24,0) node[right] {$B$};
    \draw[->] (0,-.1)--(0,1.23) node[above] {$C$};
    \draw[oseenblue,very thick,->] (1,0) arc[start angle=0,end angle=90,radius=1];
    \coordinate (z) at ({cos(38)},{sin(38)});
    \draw[oseenblue,->,thick] (0,0)--(z);
    \draw[densely dotted,gray] (z)--({cos(38)},0) (z)--(0,{sin(38)});
    \draw[->] (.19,0) arc[start angle=0,end angle=38,radius=.19];
    \node at (.38,.08) {$q_ds$};
    \fill[oseenblue] (1,0) circle (.85pt) (0,1) circle (.85pt);
    \node[below=4pt] at (1,0) {$s=0$};
    \node[left=5pt] at (0,1) {$s_d$};
    \node[above right=2pt] at (z) {$Z(s)$};
  \end{scope}
  \node[anchor=west,align=left,text width=7.1cm] at (5.0,2.1) {Reference rotation:\par\smallskip $Z(s)=\cos(q_ds)B+\sin(q_ds)C$\par\medskip Full-space error at the endpoint:\par\smallskip $\|e^{-s_dD}B-C\|_2\le C/d$\par\medskip $s_d=\pi/(2q_d)$};
\end{tikzpicture}
 \caption{Reference rotation in the orthonormal plane spanned by $B,C$. The curve is exactly $Z(s)$, not a computed orbit of $D$. Duhamel gives the displayed error in the whole space $H$, including components outside the plane.}
 \label{fig:rotation}
\end{figure}

\begin{lemma}[Transfer between the two profiles]\label{lem:rotation}
There exists $s_d\asymp d^5$ such that
\[
 \norm{e^{-s_dD}B-C}_2\le C/d.
\]
\end{lemma}
\begin{proof}
The leading pressure for the self-interaction of either profile is the multipole term $P_*(x)=M_{ij}\partial_i\partial_jN(x)=-\tfrac12\partial_{11}N(x)$, away from the origin. In fact,
\[
 P_*(x)=\frac{-2x_1^2+x_2^2+x_3^2}{8\pi|x|^5}.
\]
For $z$ in the fixed support of $V$, the difference between the exact Hessian at $de_1+z$ and the leading Hessian is
\[
 \begin{split}
 &\nabla^2p_B[B](de_1+z)-\nabla^2P_*(de_1)\\
 &\quad=\sum_{i,j}\int \big[\nabla^2\partial_{ij}N(de_1+z-y)
             -\nabla^2\partial_{ij}N(de_1)\big]B_i(y)B_j(y)\,dy .
 \end{split}
\]
All $y,z$ in the integral range over fixed bounded sets. The fifth derivatives of $N$ are $O(d^{-6})$ along the intervening line segments, and $\int |B_i B_j|\le 1$. The difference is therefore uniformly $O(d^{-6})$. The same argument for $C$ uses $-de_1$ after translation. On the axis $P_*(de_1)=-1/(4\pi d^3)$; hence $\partial_{11}P_*=-3/(\pi d^5)$. By axial symmetry, harmonicity and reflection parity, the remaining diagonal entries equal $3/(2\pi d^5)$ and off-diagonal entries vanish. Thus
\[
 \nabla^2P_*(\pm de_1)=q_d\operatorname{diag}(-2,1,1),\qquad q_d=\frac3{2\pi d^5}.
\]
The first component of $B,C$ vanishes, and $\Pp B=B$, $\Pp C=C$. Since $p_C[B]=p_B[C]=0$, (\ref{eq:D}) gives
\begin{equation}\label{eq:rot}
 DB=-q_d C+r_1,\qquad DC=q_d B+r_2,\qquad \norm{r_1}_2+\norm{r_2}_2\le Cd^{-6}.
\end{equation}
For example, $r_1=-\Pp[(\nabla^2p_B[B]-q_d\operatorname{diag}(-2,1,1))C]$, whose full $L^2$ norm is bounded by the uniform Hessian error on the support of $C$. No invariance of the two-dimensional span is required.

As a separate sign check, put $f_B=(B\cdot\nabla)B$ and $f_C=(C\cdot\nabla)C$. Since $KB=AC=0$ and $(f_B,f_C)=0$, skew symmetry gives
\[
 (DB,C)=(\Pp f_B,\Pp f_C)=-(\Qq f_B,f_C)
 =-\int (C\otimes C):\nabla^2p_B[B].
\]
The last equality uses $\Qq f_B=-\nabla p_B[B]$ and integration by parts. The leading contraction is $-(M:\nabla^2)^2N(de_1)=-\partial_{1111}N(de_1)/4=-q_d$, with error $O(d^{-6})$. This scalar check complements, but does not replace, the full-space estimate \eqref{eq:rot}.

For $Z(s)=\cos(q_ds)B+\sin(q_ds)C$, the defect $Z'+DZ$ is $O(d^{-6})$ in $H$. Duhamel and unitarity give, with $s_d=\pi/(2q_d)$,
\begin{equation}\label{eq:transfer}
 \norm{e^{-s_dD}B-C}_2\le Cd^{-1}.
\end{equation}

\end{proof}
The initial and target profiles are orthogonal because their supports are disjoint. The estimate is a full-space approximation, not an exact invariant two-mode reduction. The choice of vortex axis is what makes the leading Hessian scalar on both profiles; the equality of their quadratic tensors makes the two coupling coefficients agree. Figure~\ref{fig:rotation} separates the ideal planar rotation from the full-space approximation.

\section{Quantitative realization by group commutators}\label{sec:products}
The effective rotation of Lemma~\ref{lem:rotation} must be realized using the two actual transports. The four-factor group commutator is a classical approximation to the exponential of a Lie bracket; for bounded operators see Childs and Wiebe \cite[Lemma 1, with $k=1$]{CW}. Here the generators are unbounded, and the estimates must be uniform in $d$. We derive the product estimates from a strong integral identity, rather than a formal Baker--Campbell--Hausdorff expansion.

\begin{lemma}[A quantitative group loop]\label{lem:loop}
Put $L(h)=e^{hA}e^{hK}e^{-hA}e^{-hK}$. For $0<h\le1$,
\[
 \norm{L(h)-e^{h^2D}}_{2\to2}\le Ch^3d^{-5},\qquad
 \norm{L(h)-I}_{2\to H^m}\le C_mh^2d^{-5}.
\]
The same estimates hold with $A,K$ interchanged and $D$ replaced by $-D$.
\end{lemma}
\begin{proof}
The exact identity on smooth fields is
\begin{equation}\label{eq:double}
 [e^{hA},e^{hK}]=\int_0^h\int_0^h e^{(h-r)A}e^{(h-s)K}D e^{sK}e^{rA}\,ds\,dr.
\end{equation}
Indeed the derivative of $e^{(h-r)A}e^{hK}e^{rA}$ is $-e^{(h-r)A}[A,e^{hK}]e^{rA}$. The inner commutator is obtained by integrating the derivative of $e^{(h-s)K}Ae^{sK}$, namely $e^{(h-s)K}D e^{sK}$. Integrating both identities gives \eqref{eq:double}.

The identity extends by density with strong operator integrals (for each vector, the integrand is continuous in the Hilbert space and uniformly bounded).

For $|t|\le1$, the bounds on $AD,KD,DA,DK$ imply, e.g.,
\[
 \norm{(e^{tA}-I)D}_{2\to2}\le |t|\norm{AD}_{2\to2},\qquad
 \norm{D(e^{tA}-I)}_{2\to2}\le |t|\norm{DA}_{2\to2}.
\]
Use differentiation on smooth fields and density, or adjunction for the second bound. The same holds for $K$. In the integrand of (\ref{eq:double}) after right multiplication, replace the left and right group factors successively by the identity. More explicitly, after right multiplication the integrand is $E_1E_2 D E_3 E_4 E_5 E_6$ with $E_1=e^{(h-r)A}$, $E_2=e^{(h-s)K}$, $E_3=e^{sK}$, $E_4=e^{rA}$, $E_5=e^{-hA}$ and $E_6=e^{-hK}$. Replace $E_2$ and then $E_1$ on the left, and $E_3,E_4,E_5,E_6$ successively on the right. Every difference is bounded by the appropriate composition estimate adjacent to $D$, multiplied only by unitaries; its norm is at most $Chd^{-5}$. Summing the six differences gives $Chd^{-5}$ for the integrand. This avoids any assumption of norm continuity of the individual groups. Thus
\[
 \norm{L(h)-I-h^2D}_{2\to2}\le Ch^3d^{-5}.
\]
The bounded exponential of $D$ has a remainder $O(h^4d^{-10})$. Hence for $0<h\le1$,
\begin{equation}\label{eq:loop}
 \norm{L(h)-e^{h^2D}}_{2\to2}\le Ch^3d^{-5}.
\end{equation}
For every fixed integer $m\ge0$, the same integral gives the stronger smoothing estimate
\begin{equation}\label{eq:sobloop}
 \norm{L(h)-I}_{L^2_\sigma\to H^m_\sigma}\le C_mh^2d^{-5}.
\end{equation}
Indeed, after right multiplication by $e^{-hA}e^{-hK}$ all four factors to the right of $D$ are unitary in $L^2$; $D$ maps $L^2$ to $H^m$ by (\ref{eq:smooth}); only the two factors to its left need the short-time Sobolev bound, with total cost at most $e^{2C_mh}$. Integrate over the square of area $h^2$.

The integral can be taken strongly in $H^m$ on each input from $H$, by the smoothing bound and strong continuity in the relevant spaces. No Sobolev unitarity is assumed. The inclusion $H^m\hookrightarrow L^2$ gives the corresponding $H^m$ operator estimate.
\end{proof}

\subsection{Accumulating the rotation without losing regularity}

To realize $e^{-s_dD}$ use instead the loop with $A,K$ interchanged, denoted $\widetilde L$. The estimates hold with $-D$.

Given a small step bound $h_0$, take $N_0=\lceil s_d/h_0^2\rceil$, $h=\sqrt{s_d/N_0}\le h_0$. Then $N_0h^2=s_d$ exactly, and $h_0/\sqrt2\le h\le h_0$ when $s_d/h_0^2\ge1$.

A telescoping sum between unitaries yields
\[
 \norm{\widetilde L(h)^{N_0}-e^{-s_dD}}_{2\to2}\le C N_0 h^3d^{-5}\le C h.
\]
In Sobolev norm, applying Gronwall across all $4N_0$ pulses would give a bound growing exponentially in $N_0h$. This would be incompatible with our polynomial cost. Instead, (\ref{eq:sobloop}) yields
\[
 \widetilde L(h)^j-I=\sum_{k=0}^{j-1}(\widetilde L(h)-I)\widetilde L(h)^k.
\]
Each term maps $H$ to $H^m$ and the factors on the right are unitary in $H$. Thus for $z\in H^m_\sigma$ and $j\le N_0$,
\[
 \norm{\widetilde L(h)^j z}_{H^m}
 \le \norm{z}_{H^m}+C_m jh^2d^{-5}\norm{z}_2
 \le \norm{z}_{H^m}+C_m'\norm{z}_2.
\]
The same argument applies to the inverse loop (or to the loop with $A,K$ interchanged), since $L^{-1}-I=-(L-I)L^{-1}$.
Intermediate factors within a loop are bounded by $e^{4C_m h}$; thus the entire trajectory is uniformly bounded in $H^m$. Products act chronologically from right to left. In particular the loop $\widetilde L=e^{hK}e^{hA}e^{-hK}e^{-hA}$ is realized in the order shown in Figure~\ref{fig:pulses}. The signs follow from the convention $z_t+K_a z=0$.
\begin{figure}[htbp]
 \centering
\begin{tikzpicture}[font=\normalfont\normalsize,>=Stealth,line cap=round,x=2.85cm,y=1cm]
  \definecolor{oseenblue}{RGB}{37,78,132}
  \definecolor{oseenteal}{RGB}{25,108,108}
  \foreach \i/\lab in {0/0,1/h,2/2h,3/3h,4/4h}{
    \draw[gray!55,densely dotted] (\i,-1.55)--(\i,2.23);
    \node[above=2pt] at (\i,2.23) {$\lab$};
  }
  \draw[->] (-.06,1.25)--(4.18,1.25) node[right] {$t$};
  \draw[->] (-.06,-.10)--(4.18,-.10) node[right] {$t$};
  \node[left=4pt] at (0,1.25) {$B$};
  \node[left=4pt] at (0,-.10) {$C$};
  \draw[oseenblue,thick] (0,1.25) .. controls (.18,1.25) and (.20,2.05) .. (.5,2.05) .. controls (.8,2.05) and (.82,1.25) .. (1,1.25) -- (2,1.25) .. controls (2.18,1.25) and (2.20,.45) .. (2.5,.45) .. controls (2.8,.45) and (2.82,1.25) .. (3,1.25)--(4,1.25);
  \draw[oseenteal,thick] (0,-.10)--(1,-.10) .. controls (1.18,-.10) and (1.20,.70) .. (1.5,.70) .. controls (1.8,.70) and (1.82,-.10) .. (2,-.10)--(3,-.10) .. controls (3.18,-.10) and (3.20,-.9) .. (3.5,-.9) .. controls (3.8,-.9) and (3.82,-.10) .. (4,-.10);
  \foreach \x/\lab/\op in {.5/B/e^{-hA},1.5/C/e^{-hK},2.5/-B/e^{hA},3.5/-C/e^{hK}}{
    \node at (\x,-1.68) {$\lab$}; \node at (\x,-2.15) {$\op$};
  }
  \node at (2,-2.83) {$\widetilde L(h)=e^{hK}e^{hA}e^{-hK}e^{-hA}\approx e^{-h^2D}$};
  \node at (2,-3.42) {Execution time $4h$; effective commutator time $h^2$.};
\end{tikzpicture}
 \caption{Chronological order of the four controls. Pulse shapes are schematic; each positive pulse is normalized to time integral $h$, and each negative pulse to $-h$. The rightmost group factor acts first. The approximation has operator error $O(h^3d^{-5})$.}
 \label{fig:pulses}
\end{figure}

In each subinterval of duration $h$, replace a constant control $\pm B$ or $\pm C$ by $\pm\eta(t/h)B$ or $\pm\eta(t/h)C$, with $\eta\in C_c^\infty(0,1)$, $\int\eta=1$, $\eta\ge0$. This gives exactly the same group factor and retains the intermediate Sobolev bound.

\section{A quantitative dilation stage}\label{sec:stage}
The transfer of Section~\ref{sec:products} changes the scale of a profile but leaves it at the wrong location, with a small endpoint error. We close the stage exactly by an explicitly forced interpolation and a solenoidal translation. Only the interpolation introduces a residual; its $L^1_tL^2_x$ norm is the endpoint error.

\begin{proof}[Proof of Proposition~\ref{prop:stage}]

Choose $d$ of order $\epsilon^{-1}$ and $h_0$ of order $\epsilon$, with constants chosen to ensure $C(d^{-1}+h_0)\le\epsilon$ in the preceding estimates. The loop count is $O(\epsilon^{-7})$, and the duration before stage normalization is $4N_0h=O(\epsilon^{-6})$ (use the ceiling bound). This is a sufficient cost for this specific implementation, not an optimal-control bound. The final state $W$ satisfies $\norm{W-C}_2\le\epsilon$ and uniform $H^m$ bounds for each fixed $m$. In one extra unit of time with zero drift, interpolate $W$ to $C$ by $(1-\theta)W+\theta C$ with $\theta$ smooth nondecreasing, identically zero near the start and one near the end. Its solenoidal forcing has $L^1_tL^2_x$ norm exactly $\norm{C-W}_2$.

Since $\norm{W}_2=\norm{C}_2=1$, the exact identity
\[
 \norm{(1-\theta)W+\theta C}_2^2=1-\theta(1-\theta)\norm{W-C}_2^2
\]
shows in particular that its norm lies between $1-\epsilon$ and $1$ (for $0<\epsilon\le1$). The $H^m$ bound is preserved.

Next translate $C$ to the origin in unnormalized time $0\le s\le d$, choosing a fixed smooth nondecreasing step $\vartheta$, zero near $0$ and one near $1$, and setting
\[
 c_d(s)=d(1-\vartheta(s/d))e_1,\qquad
 |c_d'|\le C,\quad |c_d''|\le C/d.
\]
All controls other than the prescribed four-pulse loops and this translating control are identically zero; the interpolation uses zero drift. The same fixed pulse shape and spatial cutoff are used on every stage. A solenoidal compact drift equal to the translation velocity $a(t)$ on the moving support is, for example,
\[
 \operatorname{curl}\left(\tfrac12\zeta(x-c(t))(a(t)\times(x-c(t)))\right),
\]
where $c'=a$ and $\zeta$ is a fixed cutoff equal to one on a neighbourhood of the profile support. The curl is exactly $a(t)$ there, since $\operatorname{curl}(a\times x)=2a$. For the translated profile $V(x-c(t))$ the transport term is $a(t)\cdot\nabla V(x-c(t))$, which is solenoidal; thus the profile solves the inviscid equation with zero pressure. This drift has uniformly bounded $H^m$ norms and uniformly bounded first time derivative in every fixed spatial $C^m$ norm: differentiation of the cutoff and the translated coordinate costs at most a constant times $|c_d'|^2+|c_d''|$. Its instantaneous support has bounded volume and lies along the indicated segment in a fixed-width tube.

The entire construction has smooth joins in time, since controls and interpolation derivatives are zero near endpoints. Rescaling its time interval to $[0,1]$ multiplies the drift and forcing by its duration. The resulting fields satisfy all the estimates and endpoint conditions of Proposition~\ref{prop:stage}. The drift is identically zero near the endpoints. The forcing is solenoidal and smooth on this stage; the exact transport segments do not need compact support for the velocity. Their possible nonlocal tails are not discarded.
\end{proof}
The stage is approximate only in the equation, not in its endpoint conditions. This distinction is essential for the later concatenation. The table distinguishes the physical execution time before normalization from the norms on the normalized unit interval.
\begin{center}
\begin{tabular}{ll}
\toprule
Parameter & Sufficient order\\
\midrule
Distance $d$ & $\epsilon^{-1}$\\
Pulse length $h$ (before normalization) & $\epsilon$\\
Number of loops $N_0$ & $\epsilon^{-7}$\\
Total time (before normalization) & $\epsilon^{-6}$\\
$\sup_s\norm{U_\epsilon(s)}_{H^m}$ & $1$\\
$\sup_s\norm{a_\epsilon(s)}_{H^m}$ (normalized) & $\epsilon^{-6}$\\
$\norm{F_\epsilon}_{L^1L^2}$ & $\epsilon$\\
\bottomrule
\end{tabular}
\end{center}
These are sufficient bounds for this particular realization; they do not assert optimality.

\section{Uniform stage estimates on large tori}\label{sec:torus}
The Euclidean intermediate states generally have pressure-induced tails. Instead of periodizing them, we carry out the same construction on a torus of increasing period. Only the separated pressure kernel requires a new estimate.

On a torus of period $L$ use the zero-mean Green distribution
\[
 G_L(x)=L^{-3}\sum_{k\in\mathbb Z^3\setminus\{0\}}
 \frac{e^{2\pi i k\cdot x/L}}{|2\pi k/L|^2},\qquad
 -\Delta G_L=\delta_0-L^{-3}.
\] Its scaling is $G_L(x)=L^{-1}G_1(x/L)$. In a fixed ball around the origin of the unit torus, $R=G_1-N$ is smooth: distributionally $-\Delta R=-1$ there, so $R-|x|^2/6$ is harmonic. For completeness, a harmonic distribution is smooth locally: convolve first with a small radial approximate identity, then with a fixed radial mollifier supported in a smaller ball. By the mean-value property the second convolution does not change the first; sending the first radius to zero gives the original distribution as a smooth convolution locally. Thus $G_L=N+L^{-1}R(x/L)$ locally, and $\nabla^{4+r}(G_L-N)=O(L^{-5-r})$ for fixed $r$ when $|x|/L$ is within a smaller fixed ball. If $d$ is sufficiently large and $d/L$ sufficiently small, the separated-support estimate (\ref{eq:smooth}) persists with $O(d^{-5}+L^{-5})=O(d^{-5})$, uniformly in $L$.

The two-profile errors in (\ref{eq:rot}) are now $O(d^{-6}+L^{-5})$. This changes (\ref{eq:transfer}) to
\[
 O(d^{-1}+(d/L)^5).
\]
All subsequent estimates remain unchanged, except for that additive term in the endpoint approximation. In particular with $d_n\asymp n^2$, $h_{0,n}\asymp n^{-2}$, $L_n=2\pi 2^n$, the total endpoint error is $O(n^{-2})$. The Sobolev group and projection bounds used above are uniform in $L_n$ since we use Lebesgue measure and derivative-based (or equivalent Fourier) Sobolev norms.

More precisely, the endpoint error has the bound $c_1/d+c_2h+c_3(d/L)^5$. Set $d_n=D_0n^2$, $h_{0,n}=c_*n^{-2}$, taking $D_0$ large and $c_*$ small enough that the first two terms are at most $n^{-2}/3$ each. Then choose $n_0$ so large that $c_3(d_n/L_n)^5\le n^{-2}/3$ for all $n\ge n_0$. Thus the total error is at most $n^{-2}$.

The moving support and the translation path can be embedded inside one coordinate patch for all sufficiently large $n$. We work on these tori directly, not by periodizing the noncompact evolved states from $\R^3$.

The mean of a compact vortex is zero, and each projected transport preserves mean because $\int a\cdot\nabla z=0$. The interpolation also preserves mean. Thus the zero mode presents no additional contribution to the pressure, and the unit-energy endpoints remain exactly the periodized compact profiles.

\section{Infinite concentration cascade}\label{sec:cascade}
A sequence of stages of exponentially decreasing spatial scales is now run in the opposite order, from the smallest scales at early times to larger scales at later times. The choice of temporal lengths balances two costs: a short duration reduces diffusion of the concentrated state, but raises the amplitude of the rescaled drift. Since the normalized stage costs grow only polynomially in $1/\epsilon$, exponentially decreasing spatial scales compensate for this growth. We choose a summable stage error and make the duration slightly smaller than the diffusive time scale.

Choose a sufficiently large starting index $n_0$, $\ell_n=2^{-n}$, $\delta_n=\ell_n^2 n^{-2}$, $t_n=\sum_{j\ge n}\delta_j$ and $T=t_{n_0}$. Take the stages of Proposition~\ref{prop:stage} with tolerance proportional to $n^{-2}$, $d_n\asymp n^2$, $h_{0,n}\asymp n^{-2}$.

In the periodic case use the stage on the torus of period $L_n$ and the estimates of Section~\ref{sec:torus}.

On $I_n=[t_{n+1},t_n]$, let $s=(t-t_{n+1})/\delta_n$ and set
\[
 v(t,x)=\ell_n^{-3/2}U_n(s,x/\ell_n),\qquad
 b(t,x)=\frac{\ell_n}{\delta_n}a_n(s,x/\ell_n),\qquad
 f(t,x)=\frac{\ell_n^{-3/2}}{\delta_n}F_n(s,x/\ell_n).
\]
The re-scaled stage in the periodic case is exactly periodic with period $2\pi$. The Helmholtz projection commutes with the appropriate scale change, as is seen directly from its Fourier symbol.

The traces match: the left endpoint is $S_{\ell_n/2}V=S_{\ell_{n+1}}V$, the right endpoint is $S_{\ell_n}V$. This equality is exact for compact endpoint profiles, including on the fixed torus.

The drift is zero near the junctions; the other fields are constant there. No jump of $v$ and hence no distributional time atom occurs at a positive junction.

Direct changes of variables give the following bounds. In the right column, $\delta_n=\ell_n^2 n^{-2}$ and the normalized drift bound is $O(n^{12})$.
\begin{center}
\small
\begin{tabular}{lll}
\toprule
Quantity & Scaling factor & Bound on $I_n$\\
\midrule
$\sup\norm{v}_2$ & $1$ & $1$\\
$\int\norm{\nabla v}_2^2$ & $\delta_n\ell_n^{-2}$ & $Cn^{-2}$\\
$\sup\norm{b}_2$ & $\ell_n^{5/2}\delta_n^{-1}$ & $C\ell_n^{1/2}n^{14}$\\
$\int\norm{b}_2^2$ & $\ell_n^5\delta_n^{-1}$ & $C\ell_n^3n^{26}$\\
$\int\norm{\nabla b}_2^2$ & $\ell_n^3\delta_n^{-1}$ & $C\ell_n n^{26}$\\
$\int\norm{f}_2$ & $1$ & $Cn^{-2}$\\
\bottomrule
\end{tabular}
\end{center}
Each integral in the table is over the physical time interval $I_n$; the factor multiplies the corresponding normalized norm or integral. 
For example the gradient cost of $b$ is $\ell_n^3\delta_n^{-1}$ times the normalized squared gradient cost $O(n^{24})$.

For clarity, the implementation also gives the following stage bounds, useful independently of the mixed-norm conclusion. The loop count is comparable to $n^{14}$, the unnormalized duration $S_n$ to $n^{12}$, and the physical pulse width $w_n=\delta_n h_n/S_n$ to $\ell_n^2 n^{-16}$. The physical amplitude $A_n=\ell_n S_n/\delta_n$ is comparable to $\ell_n^{-1}n^{14}$. At any instant the drift support has volume $O(\ell_n^3)$ and is contained in $B_{Cn^2\ell_n}(0)$ (in a local chart on the torus). In particular the fixed controls satisfy
\begin{equation}\label{eq:control-derivatives}
 \|\partial_t b\|_\infty\lesssim\ell_n^{-3}n^{30},\qquad
 \|\nabla^j b\|_\infty\lesssim_j \ell_n^{-1-j}n^{14}\quad(j\ge0)
\end{equation}
on $I_n$. The temporal bound follows from $A_n/w_n$ on the pulses and $A_n S_n/\delta_n$ on the translating piece. No other controls are present. On subintervals of fixed relative length in each pulse, $|\eta'|$ is bounded below by a positive constant, so $\|\partial_t b\|_2\gtrsim\ell_n^{-3/2}n^{30}$ there. Their union has measure comparable to $\delta_n$. All choices so far are independent of viscosity and of the mixed-norm exponents.

\begin{figure}[htbp]
 \centering
\begin{tikzpicture}[font=\normalfont\normalsize,>=Stealth,line cap=round]
  \definecolor{oseenblue}{RGB}{37,78,132}
  \draw[->] (0,0)--(12.0,0) node[right] {$t$};
  \node[below=4pt] at (0,0) {$0$};
  \node at (.74,.45) {$\cdots$};
  \foreach \x/\r/\lab/\scale in {2.1/.18/{t_{n+2}}/{\ell_{n+2}},4.9/.36/{t_{n+1}}/{\ell_{n+1}},8.0/.72/{t_n}/{\ell_n}}{
    \draw (\x,.08)--(\x,-.08);
    \node[below=4pt] at (\x,0) {$\lab$};
    \draw[gray,densely dotted] (\x,.1)--(\x,1.9);
    \draw[oseenblue,thick,fill=oseenblue!8] (\x,2.65) circle (\r);
    \node[above=4pt] at (\x,3.55) {$S_{\scale}V$};
    \fill[oseenblue] (\x,1.25) circle (1.5pt);
  }
  \draw[oseenblue,dashed] (2.1,1.25)--(8.0,1.25);
  \node[anchor=west] at (8.35,1.25) {$\|v(t_j)\|_2=1$};
  \draw[<->] (2.1,-.75)--node[below] {$I_{n+1}$} (4.9,-.75);
  \draw[<->] (4.9,-.75)--node[below] {$I_n$} (8,-.75);
  \node[anchor=west,align=left] at (9.0,2.65) {Increasing\\spatial scale};
  \node[anchor=west] at (0,-1.8) {$v(t_j)\rightharpoonup0$ as $j\to\infty$; time spacing is schematic.};
\end{tikzpicture}
 \caption{The time intervals accumulate at zero. At each node $t_n$ the state is $S_{\ell_n}V$ with unit norm and shrinking support. The graphic depicts the exact endpoint states with schematic time spacing, not intermediate profiles or numerical data. The dashed segment merely connects the unit-norm node markers; the all-time weak trace and norm limit are justified in the text.}
 \label{fig:cascade}
\end{figure}
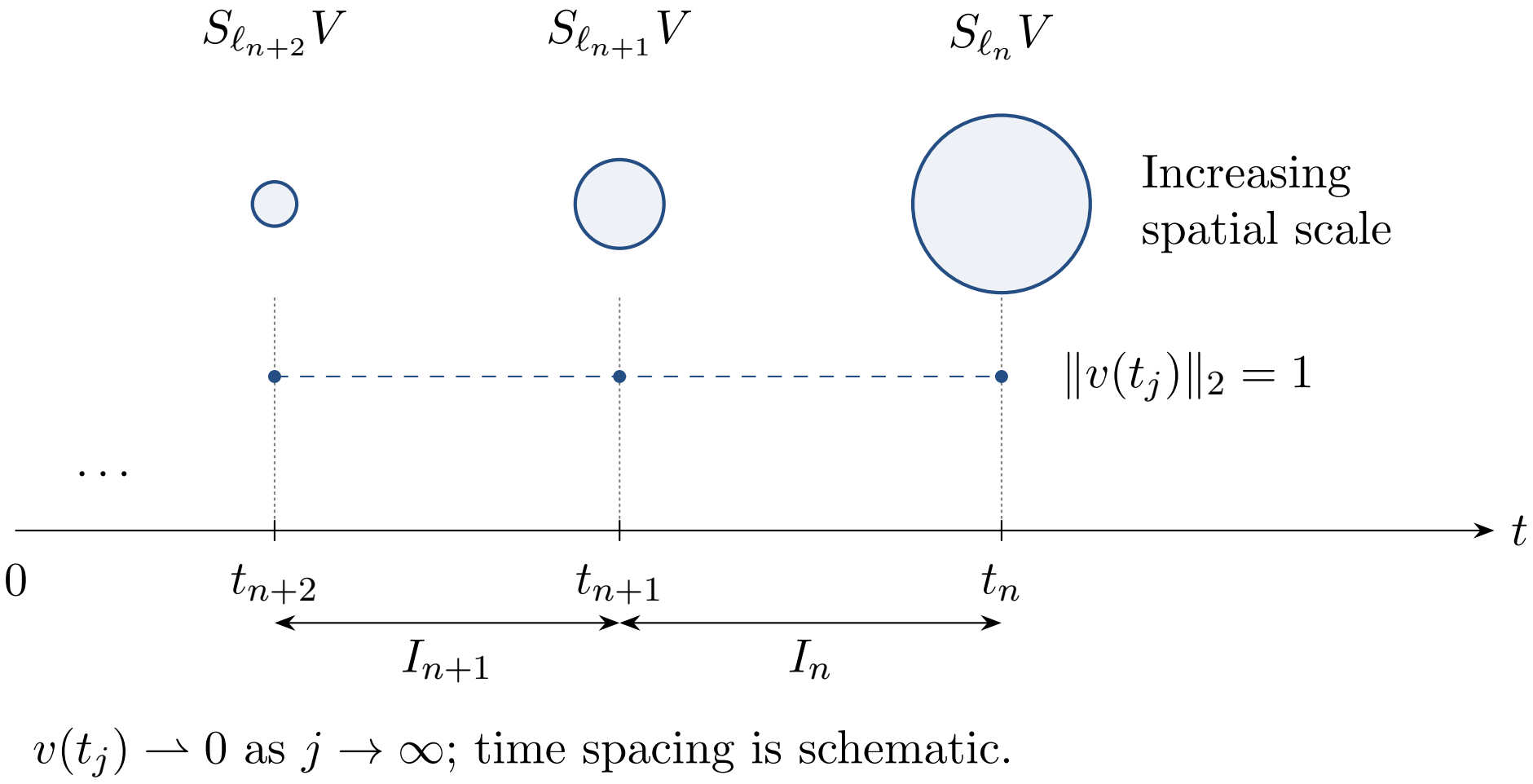

The time-integrated costs are summable; $\sup_{I_n}\norm{v}_2=1$ and $\sup_{I_n}\norm{b}_2\to0$. In particular $b\in C([0,T];H)\cap L^2H^1$ after setting $b(0)=0$; it is smooth with bounded spatial derivatives on each closed time interval away from zero. The force belongs to $L^1H$, and $v\in L^\infty H\cap L^2 H^1$. Also $\norm{v(t)}_2\to1$ as $t\downarrow0$, since the exact group segments preserve norm and interpolation has error at most $\epsilon_n$. Figure~\ref{fig:cascade} summarizes the exact node states and the weak trace proved below.

\subsection{Identification of the initial trace}
At junctions $v(t_n)=S_{\ell_n}V\rightharpoonup0$ in $H$: for any $L^2$ test, its $L^2$ norm on the shrinking support tends to zero.

On all positive times $\partial_t v+\Pp(b\cdot\nabla v)=f$. For a compactly supported smooth solenoidal test $\phi$ (or smooth periodic test), the absolute value of the time derivative of $\ip{v}{\phi}$ is bounded by
\[
 \norm\phi_\infty\norm{b}_2\norm{\nabla v}_2+\norm{f}_2\norm\phi_2,
\]
which is integrable.

Thus the pairing has a limit at zero, identified by the junction subsequence. Density and the uniform $L^2$ bound yield $v(t)\rightharpoonup0$ for all times tending to zero. Integrate the equation against a time-dependent test $\phi$ on $[t_n,T]$. The boundary term $(v(t_n),\phi(t_n))$ tends to zero, since $v(t_n)\rightharpoonup0$ and $\phi(t_n)\to\phi(0)$ in $H$. The interior terms converge by the integrability bounds above. This gives the global distributional equation with zero initial trace. This establishes $v\in C_w([0,T];H)$.

\section{Viscous evolutions and conclusion}\label{sec:viscous}
The reference trajectory $v$ solves a forced inviscid equation. We retain the same drift and construct the exact viscous solution as a limit of homogeneous evolutions starting at the nodes of the cascade.

\subsection{Comparison with the reference trajectory}
Fix $\nu>0$ and put $V_m=S_{\ell_m}V$. For $m\ge n_0$ let $U^{(m)}$ solve
\[
 \partial_t U^{(m)}-\nu\Delta U^{(m)}+\Pp(b\cdot\nabla U^{(m)})=0,
 \qquad U^{(m)}(t_m)=V_m
\]
on $[t_m,T]$ (the single point interval for $m=n_0$ may be omitted).
On every positive closed interval the drift is bounded, and the form on $X=H^1_\sigma$,
\[
 a_t(z,\psi)=\nu(\nabla z,\nabla\psi)+(b(t)\cdot\nabla z,\psi),
\]
is measurable and uniformly bounded. Its diagonal is $\nu\norm{\nabla z}_2^2$. The substitution $y(t)=e^{-(t-t_m)}U^{(m)}(t)$ adds the $H$ inner product to the form, making it coercive on $X$. The variational theorem for initial data in $H$ \cite[Vol.~I, Chapter III, \S4, pp.~235--239]{LM1972} yields $U^{(m)}\in L^2(t_m,T;X)\cap C([t_m,T];H)$ and $\partial_t U^{(m)}\in L^2(t_m,T;X^*)$. Appendix~\ref{app:chain} and cancellation of the drift imply
\[
 \norm{U^{(m)}(t)}_2^2+2\nu\int_{t_m}^t\norm{\nabla U^{(m)}}_2^2=1.
\]
The same identity for differences gives contractivity on positive intervals. No uniqueness at the singular endpoint is used.

On $[t_m,T]$ the difference $e_m=v-U^{(m)}$ has initial value zero and solves the projected viscous equation with right-hand side $f-\nu\Delta v$. All terms have the local variational regularity needed for the chain rule. Young's inequality yields
\[
 \norm{e_m(t)}_2^2+\nu\int_{t_m}^t\norm{\nabla e_m}_2^2
 \le 2\int_{t_m}^t\norm{f}_2\norm{e_m}_2+\nu\int_{t_m}^t\norm{\nabla v}_2^2.
\]
Taking the supremum of the norm over $[t_m,t]$ and solving the resulting quadratic inequality gives
\begin{equation}\label{eq:comparison}
 \sup_{t_m\le r\le t}\norm{e_m(r)}_2\le M_\nu(t):=2\int_0^t\norm{f(s)}_2\,ds+\sqrt{\nu\int_0^t\norm{\nabla v(s)}_2^2\,ds}.
\end{equation}
In particular $M_\nu(t)\to0$ as $t\downarrow0$ for each fixed $\nu>0$. Since the drift, reference path, residual and node profiles were all fixed before choosing viscosity, $M_\nu(t)\le M_{\nu_0}(t)$ for every $0<\nu\le\nu_0<\infty$. The comparison for the limiting solutions below thus holds uniformly in that interval of viscosities; no uniform gradient convergence as $\nu\downarrow0$ is asserted.

\subsection{Limit and initial trace}
For $m>k>n_0$, the homogeneous solutions $U^{(m)},U^{(k)}$ differ at $t_k$ by at most $M_\nu(t_k)$, by \eqref{eq:comparison} and $v(t_k)=V_k$. Their energy identity on $[t_k,T]$ gives
\[
 \sup_{t_k\le t\le T}\norm{U^{(m)}(t)-U^{(k)}(t)}_2^2
 +\nu\int_{t_k}^T\norm{\nabla(U^{(m)}-U^{(k)})}_2^2
 \le \tfrac32 M_\nu(t_k)^2.
\]
Consequently the sequence is Cauchy in $C([\tau,T];H)\cap L^2(\tau,T;X)$ for every $\tau>0$. These limits agree on overlaps and define $u_\nu$ on $(0,T]$. Passing to the limit on each positive interval and exhausting $(0,T]$ gives $\sup_{t>0}\norm{u_\nu(t)}_2\le1$ and $2\nu\int_0^T\norm{\nabla u_\nu}_2^2\le1$. The homogeneous projected equation holds on positive times by local convergence.

For every $t>0$, \eqref{eq:comparison} passes to the limit and yields $\norm{u_\nu(t)-v(t)}_2\le M_\nu(t)$. The all-time weak trace of $v$ and its norm limit therefore imply $u_\nu(t)\rightharpoonup0$ and $\norm{u_\nu(t)}_2\to1$. Set $u_\nu(0)=0$ in the weak topology. To obtain \eqref{eq:weak}, integrate on $[t_m,T]$ for the limit solution and send $m\to\infty$: the initial pairing tends to zero, the diffusion term is integrable by the global gradient bound, and the transport term by $\norm{u_\nu}_2\norm{b}_2\norm{\nabla\phi}_\infty$. We never extend the individual launches by zero; their possible jump terms are not part of this passage to the limit. The limit is a nonzero distributional energy-class solution.

\subsection{Pressure and energy balance}

The pressure can be recovered explicitly as $p_\nu=\sum_{ij}R_i R_j(b_j u_{\nu,i})$, where $R_i=\partial_i(-\Delta)^{-1/2}$ (zero on the constant torus mode). Indeed $-\Delta p_\nu=\partial_i\partial_j(b_j u_{\nu,i})$. For $z=b$ or $u_\nu$, interpolation gives
\[
 \norm{z}_{10/3}\le C\norm{z}_2^{2/5}\norm{z}_{H^1}^{3/5},\qquad
 \int_0^T\norm{z}_{10/3}^{10/3}\le C\norm{z}_{L^\infty_tL^2_x}^{4/3}\norm{z}_{L^2_tH^1_x}^{2}.
\]
Here the $H^1\hookrightarrow L^6$ bound is Brezis \cite[Theorem 9.9, p.~278]{Brezis2011}; on the fixed torus apply the Euclidean inequality to the periodic extension multiplied by a smooth cutoff equal to one on a fundamental cell. Thus $b,u_\nu\in L^{10/3}_{t,x}$ and $p_\nu\in L^{5/3}_{t,x}$ by the $L^p$ boundedness of the second-order Riesz transforms, $1<p<\infty$. For the Euclidean estimate compose the first-order Riesz transforms of \cite[Propositions 4.15--4.16, pp.~74--75]{RP2019}. On the torus the same bound follows by localization of the periodic Green distribution, as detailed in Appendix~\ref{app:pressure}.

For clarity, the spatial terms of the projected weak equation belong to $L^{4/3}(0,T;H^{-1})$, since $b\in L^4_tL^3_x$ and $u_\nu\in L^2_tL^6_x$ give $u_\nu\otimes b\in L^{4/3}_tL^2_x$. Smooth solenoidal tests are dense in $H^1_\sigma$ (with the constant modes retained on a torus). Thus the projected time derivative is represented by the same dual-space identity. The Helmholtz projection extends to $H^{-1}$ and $\Qq\operatorname{div}(u_\nu\otimes b)=-\nabla p_\nu$ by its Fourier symbol, where $(u_\nu\otimes b)_{ij}=u_{\nu,i}b_j$.

After testing in time, the projected residual belongs to $H^{-1}$ and is solenoidal. It pairs to zero with every $H^1$ field, because the Helmholtz projection maps that space to $H^1_\sigma$, in which the solenoidal tests are dense. The complementary part is canceled by the pressure gradient by the preceding Fourier identity. This recovers the full equation without an extra harmonic gradient. The initial pairing for arbitrary tests follows from the weak $L^2$ trace, or directly by integrating the full equation on positive intervals and passing to zero, using $p_\nu\in L^{5/3}_{t,x}$.

On every interval $[s,T]$ with $s>0$ the drift is bounded, so the projected time derivative lies in $L^2(s,T;(H^1_\sigma)^*)$. The same Hilbert-triple chain rule supplies strong continuity there and the standard energy identity.

More explicitly, for $0<s<t\le T$,
\[
 \tfrac12\norm{u_\nu(t)}_2^2+\nu\int_s^t\norm{\nabla u_\nu(r)}_2^2\,dr
 =\tfrac12\norm{u_\nu(s)}_2^2.
\]
Sending $s\downarrow0$, using the limiting norm and the integrable dissipation, proves the final identity in Theorem~\ref{thm:main}.

The drift and inviscid construction were independent of $\nu$.

This proves Theorem~\ref{thm:main} on both domains. The positive initial energy is a consequence of the limiting $L^2$ norm, not an assumed property of the solution.

\section{Consequences and comparison with uniqueness results}\label{sec:consequences}
\begin{corollary}[Scalar--vector distinction]\label{cor:scalar}
On $\T^3$ there exists a drift $b\in C_tL^2_\sigma\cap L^2_tH^1_\sigma$ such that, for every $\nu>0$, the scalar equation $\rho_t-\nu\Delta\rho+b\cdot\nabla\rho=0$ has at most one distributional solution in $L^\infty_tL^2_x\cap L^2_tH^1_x$ for each prescribed scalar $L^2$ datum, whereas the solenoidal vector equation \eqref{eq:oseen} has more than one such solution for zero weak datum.
\end{corollary}
\begin{proof}
Use the periodic drift of Theorem~\ref{thm:main}. It is in $L^2_tL^2_x$. The scalar result is \cite[Definitions 2.1, 2.3 and Theorem 2.7]{BCC2024}; the period and positive viscosity are changed by constant spatial and temporal rescalings, which preserve the relevant classes. Explicitly, $y=x/(2\pi)$ and $\tau=\nu t/(2\pi)^2$ give unit diffusivity on the unit torus with drift $(2\pi/\nu)b(t,2\pi y)$. The theorem for the vector problem provides the two solutions. No global energy inequality was assumed in the scalar uniqueness theorem. In particular, the pressure gradient of the nonzero periodic vector solution cannot vanish identically: otherwise each component would solve the scalar equation with zero datum and would be zero by the same uniqueness theorem.
\end{proof}

\subsection{Exact mixed-norm membership and proof of sharpness}
We now complete the proof of Theorem~\ref{thm:sharp}(2) by proving the precise mixed-norm membership of the constructed drift. Lower bounds for the actual drift, rather than the failure of an upper estimate, are needed on the critical line.

Choose the parameters with two-sided orders $d_n\asymp n^2$, $h_{0,n}\asymp n^{-2}$ as above and fix the pulse shape $\eta$. Before stage normalization, the number of loops is $\asymp n^{14}$ and their duration is $\asymp n^{12}$. Translation and interpolation occupy only $O(n^2+1)$ additional time. On a fixed positive fraction of each pulse the pulse shape is bounded below by a positive constant, so on a subset of $I_n$ of measure comparable to $\delta_n$, $b$ is a rescaled copy (up to sign and bounded scalar factor) of $B$ or $C$ of physical amplitude $\asymp \ell_n^{-1}n^{14}$. On the whole stage its $L^q$ norm is bounded by the same amplitude times $C_q\ell_n^{3/q}$, including the translated compact drift. Thus for $1\le p<\infty$, $1\le q\le\infty$,
\begin{equation}\label{eq:driftnorm}
 \int_{I_n}\norm{b(t)}_q^p\,dt\asymp
 \ell_n^{2+p(3/q-1)}n^{14p-2}.
\end{equation}
The convention is $3/\infty=0$; constants may depend on $p,q$ and fixed profiles, not on $n$. These are two-sided bounds for the chosen implementation only. In particular $b\notin L^2_tL^\infty_x$ and $b\notin L^\infty_tL^3_x$, but $b\in L^4_tL^4_x$ since $\sum_n\ell_n n^{54}<\infty$. The weak-$L^2$ time quasi-norm of $\norm{b(t)}_\infty$ is infinite: its lower bound on the active sets is $c\ell_n^{-1}n^{14}\sqrt{\delta_n}=cn^{13}$. Spatial derivatives on the same pulses give $\int_{I_n}\norm{\nabla b}_\infty\,dt\gtrsim n^{12}$, so $b\notin L^1_tW^{1,\infty}_x$.

The witness also satisfies the logarithmic integrability condition of Cheskidov and Liu \cite[Theorems 1--2]{CL2026}: for every fixed $A>0$,
\[
 \int_0^T G_A(\norm{b(t)}_\infty)\,dt<\infty,
 \qquad G_A(s)=s^2\exp\{-A[\log(e+s)]^{3/4}\}.
\]
Indeed $G_A$ is eventually increasing, is bounded on bounded intervals, and the stage supremum is bounded by $C\ell_n^{-1}n^{14}$. Its contribution is at most $C_A\delta_n+C n^{26}\exp(-c A n^{3/4})$ for all sufficiently large $n$, a summable sequence. This is a property of the same witness, not a sharp criterion for general logarithmic gauges.

The same two-sided bounds identify the complete mixed-norm membership region of this particular drift, including the endpoints:
\begin{equation}\label{eq:membership}
 b\in L^p_tL^q_x\quad\Longleftrightarrow\quad \frac2p+\frac3q>1,
 \qquad 1\leq p,q\leq\infty,
\end{equation}
where $1/\infty=0$. Indeed, for finite $p$, the series in \eqref{eq:driftnorm} converges if the exponent of $\ell_n$ is positive; if it is zero, the exponent $14p-2\geq12$ makes it diverge, and a negative exponent gives exponential divergence. For $p=\infty$, the upper and lower pulse estimates give $\operatorname{ess\,sup}_{I_n}\|b\|_q\asymp \ell_n^{3/q-1}n^{14}$, which is bounded over $n$ exactly when $q<3$.

\begin{figure}[htbp]
 \centering
\begin{tikzpicture}[font=\normalfont\normalsize,>=Stealth,line cap=round]
  \definecolor{oseenblue}{RGB}{37,78,132}
  \definecolor{oseengreen}{RGB}{34,111,76}
  \begin{scope}[x=6.9cm,y=6.9cm]
    \fill[oseenblue!7] (0,0) rectangle (1,1);
    \fill[oseengreen!35] (0,0)--(.5,0)--(0,{1/3})--cycle;
    \fill[pattern=north east lines,pattern color=gray!65] (0,.5)--(1,.5)--(1,{1/6})--(.5,{1/6})--cycle;
    \draw[gray!65] (0,0) rectangle (1,1);
    \draw[oseengreen,very thick] (0,{1/3})--(.5,0);
    \draw[gray!85,dashed,thick] (0,.5)--(.5,{1/6});
    \draw[->] (0,0)--(1.12,0) node[right] {$1/p$};
    \draw[->] (0,0)--(0,1.09) node[above] {$1/q$};
    \foreach \x/\lab in {0/0,.25/{1/4},.5/{1/2},.75/{3/4},1/1}{\draw (\x,.009)--(\x,-.009) node[below=3pt] {$\lab$};}
    \foreach \y/\lab in {.1666667/{1/6},.3333333/{1/3},.5/{1/2},1/1}{\draw (.009,\y)--(-.009,\y) node[left=3pt] {$\lab$};}
    \node[align=center] at (.51,.78) {One counterexample\\$2/p+3/q>1$};
    \node[align=center] at (.14,.105) {Unique};
    \fill[oseengreen] (0,{1/3}) circle (1.7pt) (.5,0) circle (1.7pt);
    \fill[oseenblue] (0,.5) circle (1.7pt) (.5,{1/6}) circle (1.7pt) (.25,.25) circle (1.7pt);
    \node[anchor=south west,fill=white,inner sep=1.5pt] at (.01,.5) {$L^\infty_tL^2_x$};
    \node[anchor=south west,fill=white,inner sep=1.5pt] at (.01,{1/3}) {$L^\infty_tL^3_x$};
    \node[anchor=west,fill=white,inner sep=1.5pt] at (.27,.25) {$L^4_tL^4_x$};
    \node[anchor=north west,fill=white,inner sep=1.5pt] at (.52,{1/6}) {$L^2_tL^6_x$};
    \node[anchor=south west,fill=white,inner sep=1.5pt] at (.52,.015) {$L^2_tL^\infty_x$};
  \end{scope}
  \begin{scope}[shift={(8.4,6.45)}]
    \fill[oseengreen!35] (0,-.11) rectangle (.42,.11);
    \node[anchor=west,text width=4.65cm] at (.58,0) {Unique for $2/p+3/q\le1$};
    \fill[oseenblue!7] (0,-1.11) rectangle (.42,-.89);
    \node[anchor=west,text width=4.65cm] at (.58,-1) {One counterexample};
    \fill[pattern=north east lines,pattern color=gray!65] (0,-2.31) rectangle (.42,-2.09);
    \node[anchor=west,text width=4.65cm] at (.58,-2.2) {Energy-class inclusions on $\mathbb R^3$};
    \draw[oseengreen,very thick] (0,-3.4)--(.42,-3.4);
    \node[anchor=west,text width=4.65cm] at (.58,-3.4) {Critical line (included)};
    \draw[gray!85,dashed,thick] (0,-4.5)--(.42,-4.5);
    \node[anchor=west,text width=4.65cm] at (.58,-4.5) {Energy interpolation};
  \end{scope}
\end{tikzpicture}
 \caption{Sharp mixed-norm threshold in reciprocal coordinates. The darker triangular region, including the solid critical segment and its endpoints, guarantees uniqueness for every solenoidal drift in the corresponding mixed space, in the distributional energy class. The lighter complementary region is the membership region of the single constructed drift, which gives nonuniqueness throughout that region in the existential sense. Hatching marks the inclusions from the energy regularity of the drift alone on $\R^3$ (also valid on the torus).}
 \label{fig:exponents}
\end{figure}
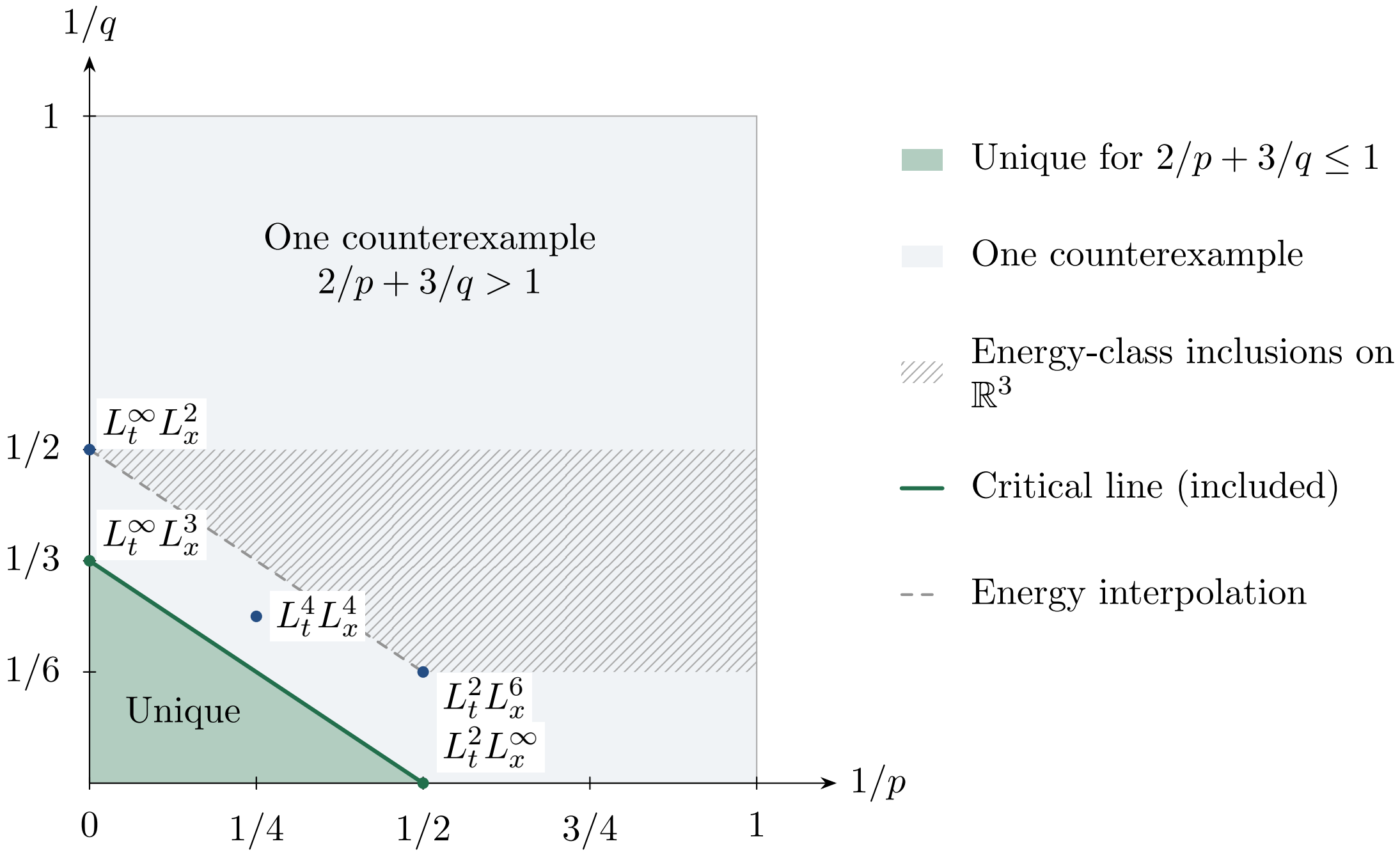

Figure~\ref{fig:exponents} shows this region together with the common energy-class inclusions on $\R^3$ and $\T^3$. Interpolation of $L^\infty_tL^2_x$ and $L^2_tL^6_x$, followed by finite-time inclusions, gives $2/p+3/q\geq3/2$ for $2\leq q\leq6$. On the fixed torus one additionally obtains smaller spatial exponents $1\leq q<2$ by finite-volume inclusion. The point $(1/4,1/4)$ lies outside this energy interpolation region but inside \eqref{eq:membership}. Together with Theorem~\ref{thm:sharp}(1), this identifies the sharp threshold for a universal guarantee of uniqueness in the distributional energy class. The drift is excluded from the entire closed uniqueness region. The shaded energy interpolation region refers to the integrability of the drift alone.

The standing $L^2_tL^\infty_x$ assumption in \cite[\S5.3, opening hypotheses and Proposition 5.9]{Li2026} fails by \eqref{eq:driftnorm}. The critical norms used in the adjoint argument of \cite[Appendix A, Theorem A.3]{CLuo2022} fail as well, including the $C_tL^3_x$ endpoint. Their drift is a Navier--Stokes solution. In the inviscid setting, \cite[Lemma 2.5]{KW2026} assumes both $L^\infty_tW^{1,q}_x$ for some $q>1$ and $L^1_tW^{1,\infty}_x$; the latter condition fails here.

\begin{remark}[An obstruction at the adjoint endpoint]\label{rem:adjoint}
Let $E_\nu(t,s)$ be the homogeneous viscous propagator on positive intervals, constructed as above for arbitrary data in $H$. For fixed $\nu$ choose $k>n_0$ with $M_\nu(t_k)<1/4$. The backward adjoint with terminal datum $V_k$ is $\psi(s)=E_\nu(t_k,s)^*V_k$ for $0<s\le t_k$. Indeed the time-reversed variational equation has drift $-b$ and diffusion $\nu$, and the bilinear version of the chain rule identifies its solution with this adjoint. Contractivity gives $\norm{\psi(s)}_2\le1$. For $m>k$, \eqref{eq:comparison} on the finite interval $[t_m,t_k]$ implies
\[
 (V_m,\psi(t_m))=(E_\nu(t_k,t_m)V_m,V_k)\ge 1-M_\nu(t_k)>3/4.
\]
Since $V_m\rightharpoonup0$, no subsequence of $\psi(t_m)$ converges strongly in $H$: pairing with any hypothetical strong limit would give zero. Thus a uniform $H$ bound on the positive-time adjoint does not provide the strong trace required to pass a moving test against weakly vanishing node data. This observation does not exclude other duality arguments.
\end{remark}

\begin{remark}[An additional integrability distinction]
The constructed $u_\nu$ does not belong to $L^4_tL^4_x$. At the beginning of each stage the fixed smooth pulse vanishes on an interval of pre-normalization length comparable to $h_n$ (the rounded pulse length, comparable to $h_{0,n}$). In physical time this yields a plateau of length comparable to $\delta_n h_n/n^{12}\asymp \ell_n^2 n^{-16}$ with $v=S_{\ell_n/2}V$. By (\ref{eq:comparison}), the $L^2$ mass norm of $u_\nu$ on the support of this compact profile is at least $1/2$ for all sufficiently large $n$, for each fixed $\nu$. The support of the reference profile $S_{\ell_n/2}V$ has measure at most $C\ell_n^3$; H\"older on that set gives $\norm{u_\nu}_4^4\ge c\ell_n^{-3}$. Integrating over the plateaus gives the divergent series $\sum_n c\ell_n^{-1} n^{-16}$. This does not claim that $u_\nu$ itself is compactly supported.
\end{remark}

\subsection{Scope}
The defect occurs at the initial endpoint. On every strictly positive time interval the constructed solution satisfies the usual energy identity and is strongly continuous in $L^2$. Shifting the construction to an interior time and extending it by zero before that time gives a distributional solution with strong zero trace at the original initial time; its weak zero trace at the activation time excludes an atom in the momentum equation, but strong continuity fails there. The shifted drift may lose smoothness at the activation time. For this drift a difference which is strongly continuous and zero at activation vanishes thereafter by positive-time contraction. Neither construction yields nonuniqueness among globally energy-admissible solutions with zero datum. The drift is prescribed independently of $u_\nu$, so the theorem does not establish nonuniqueness for Navier--Stokes. Whether a distinct mechanism could produce nonuniqueness for globally strongly continuous energy-class solutions of the prescribed-drift system is not settled by this argument.

\appendix
\section{The Hilbert-triple energy identity}\label{app:chain}
Let $X\subset H\subset X^*$ be a dense Hilbert triple. If $z\in L^2(J;X)$ and $z'\in L^2(J;X^*)$, then $z$ has a representative in $C(\overline J;H)$ and
\begin{equation}\label{eq:chain}
 \norm{z(t)}_H^2-\norm{z(s)}_H^2=2\int_s^t\langle z'(r),z(r)\rangle\,dr.
\end{equation}
The continuity statement is the trace theorem of Lions and Magenes \cite[Vol.~I, Chapter I, Proposition 2.1 and Theorem 3.1, pp.~18--20]{LM1972}. For the identity, reflect $z$ across the endpoints (it is continuous in $X^*$ by its $H^1(J;X^*)$ regularity), and convolve in time. The smooth approximations $z_j$ converge in $L^2(J;X)$ and their derivatives converge in $L^2(J;X^*)$. To justify convergence also at every time, apply the smooth energy identity to $q=z_j-z_k$ and choose a time where $\norm{q}_H^2$ is no larger than its mean on $J$. Then
\[
 \sup_{t\in J}\norm{q(t)}_H^2
 \le |J|^{-1}\norm{q}_{L^2(J;H)}^2+2\norm{q'}_{L^2(J;X^*)}\norm{q}_{L^2(J;X)}.
\]
The approximations are Cauchy in $C(\overline J;H)$ and passing to the limit in their identities proves \eqref{eq:chain}. This argument also explains why the integrability exponent $4/3$ available at the initial endpoint is insufficient for this particular chain rule.

\section{Pressure multipliers on a torus}\label{app:pressure}
We only need the second-order multipliers $R_iR_j=\partial_{ij}(-\Delta)^{-1}$. On $\R^3$ they are bounded on $L^p$ for $1<p<\infty$ by the Calder\'on--Zygmund theory, as in \cite[Propositions 4.15--4.16, pp.~74--75]{RP2019}. On the fixed torus choose a smooth cutoff $\chi$ supported in a small coordinate ball and equal to one near zero. The distribution $G_L-\chi N$ is smooth everywhere on the torus, by the local Green expansion in Section~\ref{sec:torus} and elliptic regularity away from zero. Therefore $\partial_{ij}G_L$ is a smooth kernel plus the periodization of $\partial_{ij}(\chi N)$. The latter differs from $\chi\partial_{ij}N$ by smooth compactly supported kernels. For a smooth periodic input $g$, choose finitely many smooth partition-of-unity factors $\psi_\alpha$ supported in small coordinate balls and lift $g_\alpha=\psi_\alpha g$ by zero to $\R^3$. Choose each ball small enough that the support of $\partial_{ij}(\chi N)$ added to it lies in a single larger coordinate patch. In that patch the localized periodic convolution equals the Euclidean convolution $\partial_{ij}(\chi N)*g_\alpha$; outside it the localized convolution is zero. On the bounded output patch,
\[
 \partial_{ij}(\chi N)*g_\alpha
 =\partial_{ij}N*g_\alpha + \partial_{ij}((\chi-1)N)*g_\alpha.
\]
The second kernel is smooth since $\chi-1$ vanishes near zero, and bounded on the bounded difference set of input and output coordinates. Its contribution is bounded in $L^p$ by $C\norm{g_\alpha}_p$ using H\"older on the bounded input patch. The first is the Euclidean second-order Riesz transform. Summing the finitely many localized bounds and the smooth periodic remainder gives the asserted $L^p$ estimate. Density extends it to every $g\in L^p$; the constant mode is annihilated because the kernel is a periodic derivative. This argument concerns a fixed torus only; no uniform $L^p$ bound in the growing period is used in the stage estimates, which require only $L^2$ Sobolev bounds.

\section*{Use of generative AI}
During the preparation of this manuscript, the authors used ChatGPT (OpenAI) as an AI-assisted tool. The authors have critically reviewed, verified, and edited all AI-assisted content and take full responsibility for the accuracy, originality, scientific integrity, and final content of the published work.

% Bibliography embedded from the recovered references.bib (amsplain).
\providecommand{\bysame}{\leavevmode\hbox to3em{\hrulefill}\thinspace}
\providecommand{\MR}{\relax\ifhmode\unskip\space\fi MR }
\providecommand{\MRhref}[2]{%
  \href{http://www.ams.org/mathscinet-getitem?mr=#1}{#2}
}
\providecommand{\href}[2]{#2}

\end{document}